\documentclass{article}

\usepackage{amsfonts,bm,authblk,dsfont,amssymb}
\usepackage[mathscr]{euscript}
\usepackage{mathrsfs}
\usepackage{amsmath}
\usepackage{amsthm}
\usepackage{indentfirst}
\usepackage[title,titletoc]{appendix}
\usepackage{enumitem}
\usepackage{xcolor}
\usepackage{stmaryrd}

\usepackage{tikz} 
\usetikzlibrary{arrows.meta}

\pgfmathdeclarefunction{frontk}{1}{%
  \pgfmathparse{sqrt(4+(#1+.25)^2)-(#1+.25)}}
\newcommand{\upperfront}{%
  plot[variable=\s,domain=1.07437:0,samples=41,smooth]
    ({-(1+4*\s)*sqrt(frontk(\s)/2)},{frontk(\s)-\s})
  arc (118.02018:61.97982:2)
  -- plot[variable=\s,domain=0:1.07437,samples=41,smooth]
    ({(1+4*\s)*sqrt(frontk(\s)/2)},{frontk(\s)-\s})}
\tikzset{
  front diagram/.style={scale=.72,line cap=round,line join=round,
    font=\footnotesize,inner sep=1.5pt,>={Stealth[length=4pt,width=3.2pt]}},
  front/.style={line width=.6pt},
  axis/.style={line width=.3pt,->},
  guide/.style={line width=.35pt,dash pattern=on 2pt off 1.7pt},
  route/.style={line width=1.05pt,->}
}

\numberwithin{equation}{section}
\newtheorem{theorem}{Theorem}[section]
\newtheorem{proposition}[theorem]{Proposition}
\newtheorem{lemma}[theorem]{Lemma}

\newtheorem{remark}[theorem]{Remark}

\newtheorem{definition}[theorem]{Definition}

\newtheorem*{theorem*}{Theorem}

\newcommand{\db}[1]{\llbracket#1\rrbracket}

\newcommand{\dso}{\mathds{1}}
\newcommand{\e}{\varepsilon}
\newcommand{\be}{{\mathbf{e}}}
\newcommand{\bH}{\mathbb{H}}

\makeatletter 
\def\buildmath#1{
    \expandafter\def\csname bb#1\endcsname{\mathbb{#1}}   
    \expandafter\def\csname bs#1\endcsname{\boldsymbol{#1}}
    \expandafter\def\csname cal#1\endcsname{\mathcal{#1}}  
    \expandafter\def\csname frak#1\endcsname{\mathfrak{#1}}
    \expandafter\def\csname rm#1\endcsname{\mathrm{#1}}    
    \expandafter\def\csname bf#1\endcsname{\mathbf{#1}}    
}
\def\buildmathletters#1{
    \ifx#1\relax\else
        \buildmath{#1}
        \expandafter\buildmathletters 
    \fi
}
\buildmathletters ABCDEFGHIJKLMNOPQRSTUVWXYZabcdefghijklmnopqrstuvwxyz\relax
\makeatother

\usepackage[colorlinks=true,linkcolor=teal,citecolor=cyan]{hyperref}

\title{A Hamilton-Jacobi approach for asymptotic propagation speed of a field-road model, I: Wentzell-type boundary condition}
\author[1]{Haomin Huang\footnote{E-mail: huanghaomin89@hotmail.com}}
\affil[1]{School of Mathematics and Physics, China University of Geosciences, Wuhan 430074, P.R. China}

\begin{document}

\maketitle

\begin{abstract}
We study the spread of a population governed by the Fisher--KPP equation in the plane with a Wentzell-type boundary condition on a road. We prove that the rescaled logarithmic phase converges locally uniformly at positive times to the unique viscosity solution of a Hamilton--Jacobi obstacle problem with singular initial data. We establish comparison by recasting the road condition in flux-limited form. The zero set of the limiting phase recovers the expansion shape obtained by Chen, He, and Wang. A variational representation in terms of local time on the road yields the optimal paths to the front and an explicit formula for the horizontal spreading speed.


\end{abstract}

\tableofcontents

\section{Introduction}\label{sec:1}

We study the asymptotic expansion shape and the directional spreading speeds for the Fisher--KPP equation in the plane with a Wentzell-type boundary condition on the road $y=0$ \cite{Wentzell1959,Li2017}. We write $X=(x,y)$ for a point in the plane and $0$ for the spatial origin. The population density
$u$ satisfies
\begin{equation}\label{eq:EBC}
\begin{cases}
u_t-\Delta u=u(1-u), &x\in \bbR,\ y\neq0,\ t\in\bbR_+,\\
\db{u}=0,\ \ \db{u_y}=-2au_{xx},& x\in\bbR,\ y=0,\ t\in\bbR_+,\\
u(X,0)=u_0(X), &X\in\bbR^2,
\end{cases}
\end{equation}
where $\db{\cdot}$ denotes the jump at $\{y=0\}$, i.e.,
$$
\db{u}:=u(x,0+,t)-u(x,0-,t),
$$
and $a>0$. We write $\bbR_+=(0,\infty)$ and $\overline{\bbR_+}=[0,\infty)$, and assume throughout that the initial datum $u_0$ is smooth, compactly supported, nonnegative, and not identically zero.

Li and Wang derived \eqref{eq:EBC} from a field-road model with a road of width $\delta$ \cite{Li2017}. In the full model, the density $u^\delta$ diffuses at rate $\sigma$ on the road and at rate $1$ in the surrounding field. It satisfies
\begin{equation}\label{eq:full}
\begin{cases}
u^\delta_t-\nabla\cdot(\bar\sigma \nabla u^\delta)=u^\delta(1-u^\delta), &(X,t)\in \bbR^2\times\bbR_+,\\
u^\delta(X,0)=u_0(X), &X\in\bbR^2,
\end{cases}
\end{equation}
where
$$
\bar{\sigma}(y)=\begin{cases}
\sigma, &0<y<\delta,\\
1,&\text{otherwise}.
\end{cases}
$$
The product $\sigma\delta$ measures the transport capacity of the road.
For $0\le u_0\le1$, Li and Wang \cite[Theorem~3.3]{Li2017} showed that,
as $\delta\to0$ with $\sigma\delta\to2a$, $u^\delta$ converges to the
solution of \eqref{eq:EBC} in $C([0,T];L^2_{\mathrm{loc}}(\bbR^2))$
for every $T>0$. We use the normalization of Chen, He, and Wang
\cite{Chen2023}, in which the road coefficient is $2a$.
For the initial data considered here, \eqref{eq:EBC} admits a unique
bounded solution, positive and continuous for $t>0$ and smooth up to
the road on each side, with initial trace $u_0$ in $L^2_{\mathrm{loc}}(\bbR^2)$
\cite{Li2017,Chen2023}. Li and Wang also determined the horizontal
spreading speed and derived other effective boundary conditions under
different scalings of the diffusivity. For effective boundary conditions
in bounded domains, see \cite{Li2014,Li2021}.

Chen, He, and Wang \cite{Chen2023} characterized the asymptotic expansion shape $\Omega$ for
\eqref{eq:EBC}. For $t>0$, set
\begin{equation}\label{eq:phi}
\begin{aligned}
\varphi^*(X,t)
&=\min_{s\ge0}
\left\{\frac{x^2}{4(t+as)}+\frac{(|y|+s)^2}{4t}\right\},\\
\Omega
&=\{X\in\bbR^2:\varphi^*(X,1)<1\}.
\end{aligned}
\end{equation}
The following properties relate $\varphi^*$ to $\Omega$ and to the
directional spreading speeds.
\begin{enumerate}
\item \emph{Asymptotic expansion shape.}
For smooth, nonnegative, nontrivial initial data of compact support,
Chen, He, and Wang \cite[Theorem~1.1]{Chen2023} proved that, for every $\nu\in(0,1)$,
\[
\lim_{t\to\infty}\sup_{X\in \nu t\Omega}|u(X,t)-1|=0,
\qquad
\lim_{t\to\infty}\sup_{X\notin t\Omega}u(X,t)=0.
\]
Thus $\Omega$ is the asymptotic expansion
shape in the rescaled coordinates $(x/t,y/t)$, and $t\partial\Omega$
gives the leading-order position of the front in the original coordinates.

\item \emph{Scaling and minimization.}
The function $\varphi^*$ is even in each spatial variable and satisfies
$\varphi^*(tX,t)=t\varphi^*(X,1)$ for $t>0$. Hence
$t\Omega=\{X\in\bbR^2:\varphi^*(X,t)<t\}$.
The expression minimized in \eqref{eq:phi} is strictly convex in $s$
and has a unique minimizer $s^*$ \cite[Lemma~2.1]{Chen2023}.
If $ax^2\le 2t|y|$, then $s^*=0$ and
$\varphi^*(X,t)=(x^2+y^2)/(4t)$.
If $ax^2>2t|y|$, then $s^*$ is the unique positive solution of the
first-order condition
\[
2(|y|+s)(t+as)^2=atx^2,
\]
and $\varphi^*(X,t)<(x^2+y^2)/(4t)$.

\item \emph{Geometry and directional spreading speeds.}
By \cite[Lemma~2.3]{Chen2023}, the set $\Omega$ is strictly convex, contains the disk $B_2(0)$, and has
the polar representation
\[
\Omega=\{r(\cos\theta,\sin\theta):0\le\theta<2\pi,\ 0\le r<R(\theta)\}.
\]
Here $R(\theta)$ is the asymptotic spreading speed in the direction
$(\cos\theta,\sin\theta)$. It is even and $\pi$-periodic, and its restriction to $[0,\pi]$ is of class $C^1$.
With $\theta$ measured from the positive $x$-axis, the critical angle is
\[
\theta_0=\arcsin\!\left(\frac{2a}{1+\sqrt{1+4a^2}}\right).
\]
In the first quadrant, $R(\theta)$ decreases strictly from $R(0)>2$
to $2$ on $[0,\theta_0]$ and equals $2$ throughout $[\theta_0,\pi/2]$.
Thus the road enhances the speed precisely in directions making an angle
less than $\theta_0$ with the road, as illustrated in
Figure~\ref{fig:shape}.
\end{enumerate}
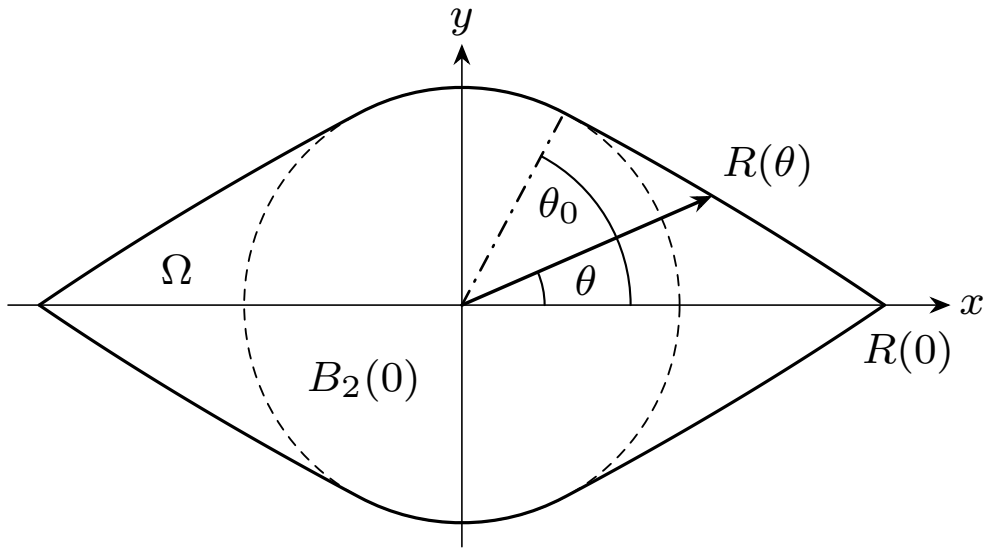
\begin{figure}[ht]
  \centering
  \begin{tikzpicture}[front diagram]
    \draw[guide] (0,0) circle (2);
    \draw[axis] (-4.17,0)--(4.49,0) node[right] {$x$};
    \draw[axis] (0,-2.22)--(0,2.40) node[above] {$y$};
    \draw[front] \upperfront;
    \draw[front,yscale=-1] \upperfront;
    \draw[dash dot,line width=.5pt] (0,0)--(0.93956,1.76556);
    \draw[->,line width=.65pt] (0,0)--(2.30121,1.00286) node[above right] {$R(\theta)$};
    \draw[thin] (.76,0) arc (0:23.54742:.76);
    \draw[thin] (1.55,0) arc (0:61.97982:1.55);
    \node at (1.14,.23) {$\theta$};
    \node at (.90,.92) {$\theta_0$};
    \node[below] at (4.10,-.16) {$R(0)$};
    \node at (-.90,-.69) {$B_2(0)$};
    \node at (-2.62,.33) {$\Omega$};
  \end{tikzpicture}
  \caption{The expansion shape $\Omega$. The dashed circle bounds $B_2(0)$,
  and the dash-dotted ray marks the critical angle $\theta_0$.}
  \label{fig:shape}
\end{figure}

Berestycki, Roquejoffre, and Rossi \cite{Berestycki2013} introduced a field-road model in which a population in the upper half-plane exchanges individuals with a population on the road. In normalized variables, the field density $w$ and the road density $\tilde w$ satisfy
\begin{equation*}
    \begin{cases}
     w_t-\Delta w=w(1-w), &x\in \bbR,\ y>0,\ t\in\bbR_+,  \\
     \tilde{w}_t-D\tilde{w}_{xx}=\nu w(x, 0, t)-\mu \tilde{w}, &x\in \bbR,\ t\in\bbR_+,\\
     -\partial_y w(x, 0, t)=\mu \tilde{w}-\nu w(x, 0, t), &x\in \bbR,\ y=0,\ t\in\bbR_+.
    \end{cases}
\end{equation*}
Here $D$ is the road diffusivity and $\mu,\nu>0$ are the exchange rates. The horizontal spreading speed equals $2$ for $D\le 2$ and exceeds $2$ for $D>2$ \cite{Berestycki2013}. In the latter regime, Berestycki, Roquejoffre, and Rossi \cite{Berestycki2016} determined the expansion shape and the range of directions in which the road enhances spreading.

Henderson and Lam \cite{Henderson2026} derived a Hamilton--Jacobi equation for the thin-front limit of this system. They identified an effective Hamiltonian on the road and used the resulting flux-limited formulation to characterize the front in terms of optimal paths. These paths balance rapid dispersal along the road against population growth in the field. This approach recovers the spreading speeds in the half-plane and also applies to a cone bounded by two roads. In particular, when the two diffusivities differ, the faster road can enhance spreading along the slower one.

In \eqref{eq:EBC}, a single density is continuous across the road, and the jump in its normal derivative accounts for tangential diffusion. Here every $a>0$ enhances horizontal spreading \cite{Li2017,Chen2023}.

\subsection{Hamilton--Jacobi approach and main results}
We use a Hamilton--Jacobi approach to characterize the asymptotic expansion
shape of \eqref{eq:EBC}. Following the geometric optics approximation
of \cite{Evans1985,Evans1989}, we introduce the rescaled density $u^\e$
by the hyperbolic rescaling
\[
u^\e(X,t)=u\left(\frac{X}{\e},\frac{t}{\e}\right).
\]
Then $u^\e$ satisfies
\begin{equation}\label{eq:ue}
\begin{cases}
u^\e_t=\e \Delta u^\e+\e^{-1} u^\e(1-u^\e), &x\in \bbR,\ y\neq0,\ t\in\bbR_+,\\
\db{u^\e}=0,\ \ \db{u^\e_y}=-2a\e u^\e_{xx},&x\in \bbR,\ y=0,\ t\in\bbR_+,\\
u^\e(X,0)=u_0(X/\e):=g^\e(X), &X\in \bbR^2.
\end{cases}
\end{equation}
For $t>0$, define the rescaled phase $v^\e=-\e\log u^\e$, so that
\begin{equation}\label{eq:WKB}
u^\e =\mathrm{e}^{-\frac{v^\e(X,t)}{\e}}.
\end{equation}
Substitution into \eqref{eq:ue} gives the viscous Hamilton--Jacobi equation
\begin{equation}\label{eq:ve}
\begin{cases}
v^\e_t-\e \Delta v^\e+|\nabla v^\e|^2+1-\mathrm{e}^{-v^\e/\e}=0, &x\in \bbR,\ y\neq0,\ t\in\bbR_+,\\
\db{v^\e}=0,\ \ \db{v^\e_y}=-2a\left[\e v^\e_{xx}-\left(v^\e_x\right)^2\right],&x\in \bbR,\ y=0,\ t\in\bbR_+,\\
v^\e(X,0)=-\e \log g^\e, &X\text{ such that }g^\e(X)>0,\\
v^\e(X,0)=+\infty, &X\text{ such that }g^\e(X)=0.
\end{cases}
\end{equation}
The formal limit as $\e\to0$ gives the following obstacle problem for the limiting phase $v$:
\begin{equation}\label{eq:lseq}
\begin{cases}
\min\{v_t+|\nabla v|^2+1,v\}=0, &x\in \bbR,\ y\neq0,\ t\in\bbR_+,\\
\db{v}=0,\ \ \db{v_y}=2a \left(v_x\right)^2,&x\in \bbR,\ y=0,\ t\in\bbR_+.
\end{cases}
\end{equation}

The limiting phase $v$ need not be differentiable, so we interpret
\eqref{eq:lseq} in the viscosity sense of Definition~\ref{def:phase-viscosity},
using test functions that are $C^1$ up to the road on each side.
The two half-planes form a junction with the road as their common
boundary. A key step in proving comparison is to recast the jump
condition in \eqref{eq:lseq} as an evolution equation on the road.

Imbert and Monneau \cite{Imbert2017a,Imbert2017b} developed the theory of flux-limited solutions for Hamilton--Jacobi equations on networks and multidimensional junctions. In this formulation, the junction Hamiltonian is the maximum of the flux limiter and the nonincreasing parts of the branch Hamiltonians with respect to the normal momenta. Imbert and Nguyen \cite{Imbert2017c} showed how a junction condition imposed in a relaxed viscosity sense gives rise to an effective flux-limited condition. For regional control problems, Barles, Briani, Chasseigne, and Imbert \cite{Barles2018} identified the extremal Ishii solutions with flux-limited solutions corresponding to specific choices of the limiter. In the context of Fisher--KPP propagation, Lam, Nadin, and Yu \cite{LamNadinYu2025} used a flux limiter determined by a generalized principal eigenvalue to describe spreading in shifting environments.

For \eqref{eq:lseq}, the flux limiter is the effective road Hamiltonian $H_{\mathrm r}(p)=1+p^2+a^2p^4$, where $p$ is the tangential momentum. We use this Hamiltonian to prove comparison in Appendix~\ref{sec:appA} and to compute the horizontal spreading speed in Section~\ref{sec:6}. The variational interpretation of the road condition also draws on the control representation of Barles, Ishii, and Mitake \cite{Barles2012} for Hamilton--Jacobi equations with nonlinear Neumann boundary conditions.

Our first theorem identifies the limiting phase $v$ explicitly and shows that, at each $t>0$, its zero set is $\overline{t\Omega}$. Outside this set $v$ is positive, and \eqref{eq:WKB} gives exponential decay of the rescaled density as $\e\to0$.

\begin{theorem}\label{th:phase}
Let $u$ solve \eqref{eq:EBC} with nonnegative, nonzero, smooth, compactly supported initial data. As $\e\to0$, the rescaled phase $v^\e$ defined by \eqref{eq:WKB} converges locally uniformly on $\bbR^2\times\bbR_+$ to $v$. The function $v$ is the unique nonnegative continuous viscosity solution of the obstacle problem \eqref{eq:lseq} on $\bbR^2\times\bbR_+$ satisfying
\[
\begin{aligned}
v(0,t)&=0 && (t>0),\\
\lim_{\substack{(Y,\tau)\to(X,0)\\\tau>0}}v(Y,\tau)&=+\infty
&& \text{for every }X\ne0.
\end{aligned}
\]
Moreover, with $\varphi^*$ defined in \eqref{eq:phi},
\[
v(X,t)=\max\{\varphi^*(X,t)-t,\,0\}.
\]
\end{theorem}

Our second result describes the spreading of $u$ inside and outside the expanding region $t\Omega$.
\begin{theorem}\label{th:main} Let $u$ be the solution of \eqref{eq:EBC} with nonnegative, nonzero, smooth, compactly supported initial data. For every sufficiently small $\nu>0$,
\begin{align}
&\lim_{t\to\infty}\sup_{((1+\nu)t\Omega)^c}|u(\cdot,t)|=0,\label{eq:v}\\
&\lim_{t\to\infty}\sup_{(1-\nu)t\Omega}|u(\cdot,t)-1|=0.\label{eq:p}
\end{align}
\end{theorem}

\begin{remark}
The exterior estimate in Theorem~\ref{th:main} is slightly weaker than that of Chen, He, and Wang \cite[Theorem~1.1]{Chen2023}, who proved uniform decay on $(t\Omega)^c$, including $t\partial\Omega$. Estimate~\eqref{eq:v} gives uniform decay outside $(1+\nu)t\Omega$ for each sufficiently small $\nu>0$. Together with \eqref{eq:p}, it places every fixed level set $\{u(\cdot,t)=\lambda\}$, $0<\lambda<1$, between $(1-\nu)t\partial\Omega$ and $(1+\nu)t\partial\Omega$ for all sufficiently large $t$. Since $\nu$ can be arbitrarily small, these bounds still determine the leading-order position $t\partial\Omega$ of the propagation front.
\end{remark}

Justifying the formal Hamilton--Jacobi limit requires particular care at the road and at the initial time. We must show that the Wentzell condition passes to the limit in the viscosity sense and establish comparison for phases with singular initial traces. To address these issues in detail, we focus here on recovering the asymptotic expansion shape and directional spreading speeds obtained by Chen, He, and Wang \cite{Chen2023} for \eqref{eq:EBC}. We reserve extensions of the Hamilton--Jacobi approach and further applications for subsequent work.

In Section~\ref{sec:2}, we show that the positive part of $\varphi^*-t$ solves the limiting obstacle problem and state the comparison results needed for uniqueness. In Section~\ref{sec:3}, we identify both half-relaxed limits of $v^\e$ with this solution to prove Theorem~\ref{th:phase} and then deduce the spreading estimates in Theorem~\ref{th:main}. In Section~\ref{sec:6}, we derive a variational representation of $\varphi^*-t$ in terms of local time on the road, characterize the optimal paths, and compute the horizontal spreading speed from the road Hamiltonian. We conclude with a biological interpretation of the variational formula and the optimal paths. Appendix~\ref{sec:appA} proves the comparison results using the flux-limited formulation. Appendix~\ref{sec:A} establishes the estimates for the population density and the phase used in Section~\ref{sec:3}.

\section{The limiting obstacle problem}\label{sec:2}
We formulate the obstacle problem in the field and on the road and state the
comparison results used for singular initial data. We then verify that
$v(X,t)=\max\{\varphi^*(X,t)-t,0\}$ is a continuous viscosity solution
with the traces prescribed in Theorem~\ref{th:phase}.

\subsection{Viscosity formulation and comparison}
We write the limiting obstacle problem \eqref{eq:lseq} in the form
\begin{equation}\label{eq:HJs}
\begin{cases}
\min\{v_t+H(\nabla v),v\}=0, &x\in \bbR,\ y\neq0,\ t\in\bbR_+,\\
\db{v}=0,\ B[v]=0,&x\in \bbR,\ y=0,\ t\in\bbR_+,\\
\end{cases}	
\end{equation}
where 
\begin{align*}
H(p):=|p|^2+1\quad (p\in\bbR^2),\qquad B[v]:=2a v_x^2-\db{v_y}.
\end{align*}
For each $X\ne0$, the limiting phase in Theorem~\ref{th:phase}
satisfies $v(Y,t)\to+\infty$ as $(Y,t)\to(X,0)$ with $t>0$.
To handle these singular initial data, we first
establish a comparison principle across the road for bounded Lipschitz
initial data. We prescribe
\begin{equation}\label{eq:ic}
v(X,0)=g_0(X),\quad X\in \bbR^2,
\end{equation}
where $g_0$ is nonnegative, bounded, and Lipschitz continuous on $\bbR^2$.

For background on viscosity solutions, see \cite{Crandall1992}.
Let $\bH_+:=\bbR\times\bbR_+$ and $\bH_-:=\bbR\times\bbR_-$ denote the upper and lower half-planes, respectively.

\begin{definition}\label{def:phase-viscosity}
We use the following class of test functions on $\bbR^2\times \bbR_+$:
$$
\mathcal{C}^1=\{\phi\in C(\bbR^2\times \bbR_+): \phi|_{\overline{\bH_\pm}\times\bbR_+}\text{ is } C^1\}.
$$
Following \cite[Section 2.1]{Imbert2017c}, we use local extrema in viscosity tests.
By adding a constant to $\phi$, we may normalize $v-\phi$ to vanish at the test point.
All derivatives below are evaluated at the test point. On the road,
$\nabla^\pm\phi$ denotes the spatial gradient taken from $y>0$ or $y<0$,
respectively.

\begin{enumerate}
\item 
An upper semicontinuous function $v$ on $\bbR^2\times\bbR_+$ is a viscosity subsolution of \eqref{eq:HJs} if the following inequalities hold whenever $v-\phi$ attains a local maximum at $(X,t)$ with $t>0$, $v(X,t)>0$, and $\phi\in\mathcal C^1$:
\begin{align*}
    \phi_t+H(\nabla\phi)\le 0& \text{ if } y\neq 0,\\
    \min\left\{\phi_t+H(\nabla^+\phi),\phi_t+H(\nabla^-\phi), B[\phi]\right\}\le0 & \text{ if } y=0
\end{align*}

\item A nonnegative lower semicontinuous function $v$ on $\bbR^2\times\bbR_+$ is a viscosity supersolution of \eqref{eq:HJs} if the following inequalities hold whenever $v-\phi$ attains a local minimum at $(X,t)$ with $t>0$ and $\phi\in\mathcal C^1$:
\begin{align*}
    \phi_t+H(\nabla\phi)\ge 0& \text{ if } y\neq 0,\\
    \max\left\{\phi_t+H(\nabla^+\phi),\phi_t+H(\nabla^-\phi), B[\phi]\right\}\ge0 & \text{ if } y=0
\end{align*}

\item We say that $v$ is a viscosity subsolution (resp. viscosity supersolution) of \eqref{eq:HJs} and \eqref{eq:ic} on $\bbR^2\times\overline{\bbR_+}$ if, in addition, $v$ is upper (resp. lower) semicontinuous up to $t=0$ and
$$
v(X,0)\le g_0(X)\ (\text{resp. } v(X,0)\ge g_0(X)).
$$

\item Finally, $v$ is a viscosity solution if it is both a viscosity subsolution and a viscosity supersolution.
\end{enumerate}
\end{definition}

We have the following comparison principle.
\begin{proposition}[Comparison principle]\label{pr:comp}
Let $\underline v$ and $\overline v$ be a viscosity subsolution and
supersolution of \eqref{eq:HJs}, respectively, with the same initial
datum $g_0$ in \eqref{eq:ic}. If $\underline v$ is bounded above, then
$\underline v\le\overline v$ on $\bbR^2\times[0,\infty)$.
\end{proposition}

We prove Proposition~\ref{pr:comp} in Appendix~\ref{sec:appA} using the notion of a flux-limited solution introduced by Imbert and Monneau for quasi-convex Hamilton--Jacobi equations on networks \cite{Imbert2017a}. We treat the road as a junction and show that $\underline v$ and $\overline v$ are, respectively, a flux-limited subsolution and a flux-limited supersolution of the associated junction problem. We then adapt Imbert and Monneau's comparison argument for multidimensional junctions \cite{Imbert2017b}.

For the singular initial traces in Theorem~\ref{th:phase}, we use the
following consequence of Proposition~\ref{pr:comp}, proved in Appendix~\ref{sec:appA}.

\begin{lemma}[Comparison after a time shift]\label{le:singular-shift}
Let $\underline u$ and $\bar u$ be finite viscosity subsolutions and supersolutions, respectively, of \eqref{eq:HJs} on $\mathbb R^2\times(0,\infty)$. Suppose that
\[
\underline u(0,t)=0\quad\forall\ t>0,\ \text{and}\ 
\liminf_{\substack{(Y,\tau)\to(X,0)\\\tau>0}}\bar u(Y,\tau)=+\infty\quad\forall\ X\ne (0,0).
\]
Then $\underline u(X,t+\tau)\le \bar u(X,t)$ for every $X\in\mathbb R^2$ and $t,\tau>0$.
\end{lemma}

\subsection{The explicit phase}\label{sec:4}
\begin{proposition}\label{pr:explicit-phase}
The function
\begin{equation}\label{eq:lsf}
v(X,t)=\max\{0,\varphi^*(X,t)-t\}
\end{equation}
is a continuous viscosity solution of \eqref{eq:HJs} for $t>0$.
Moreover,
\begin{align}
 v(0,t)&=0 &&\text{for every }t>0,\notag\\
 \lim_{\substack{(Y,\tau)\to(X,0)\\ \tau>0}}v(Y,\tau)&=+\infty
 &&\text{for every }X\in\bbR^2\setminus\{0\}.\notag
\end{align}
\end{proposition}
\begin{proof}
\smallskip\noindent\textbf{Step 1. The branches $J^s$ and the minimizing parameter.} For $s\ge 0$, let 
\[
 \varphi(X,t;s)=\frac{x^2}{4(t+as)}+\frac{(|y|+s)^2}{4t},
\]
and $J^s := \varphi -t$. Direct computation gives
\[
J^s_t+|\nabla J^s|^2 + 1 = 0,\quad y\ne 0,\ t>0.
\]
On the road, we have
\begin{equation}\label{eq:road-derivatives}
 B[J^s]=\frac{ax^2}{2(t+ as)^2}-\frac{s}{t}.
\end{equation}

By Chen, He, and Wang \cite[Lemma~2.1]{Chen2023}, the unique minimizer $s^*(X,t)$ of $\varphi(X,t;s)$ over $s\ge 0$ is zero when $ax^2\le 2t|y|$ and otherwise is the unique positive root of
\begin{equation}\label{eq:root-s}
 2(|y|+s^*)(t+as^*)^2=atx^2.
\end{equation}
Thus $s^*$ is continuous. Set $J=\varphi^*-t=\min_{s\ge0}J^s$.

\smallskip\noindent\textbf{Step 2. The minimum in the field and on the road.}
Fix a field point $(X,t)$ and put $s=s^*(X,t)$. Suppose that
$J-\phi$ attains a local minimum at $(X,t)$. Since $J^s\ge J$ with equality
at $(X,t)$, $J^s-\phi$ also attains a local minimum there. Thus
\[
 \phi_t(X,t)+|\nabla\phi(X,t)|^2+1\ge0.
\]
This proves the supersolution inequality for the minimum.

For the subsolution inequality we use the continuity of the minimizer.
Choose $0<r<\min\{|y|,t\}$ and let $(X',t')\in B_r(X)\times(t-r,t+r)$.
Set $s'=s^*(X',t')$. Then
\[
 \varphi(X',t';s')-\varphi(X,t;s')
 \le \varphi^*(X',t')-\varphi^*(X,t)
 \le \varphi(X',t';s)-\varphi(X,t;s).
\]
As $(X',t')\to(X,t)$, we have $s'\to s$. Since $D_{X,t}\varphi$
is jointly continuous in $(X,t,s)$ in the field, both bounds have the
same linear part $D_{X,t}\varphi(X,t;s)\cdot(X'-X,t'-t)$. Hence
\[
D_{X,t}\varphi^*(X,t)=D_{X,t}\varphi(X,t;s),
\]
and thus 
\[
 D_{X,t}J(X,t)
 =\bigl(\nabla_X\varphi(X,t;s),\,\partial_t\varphi(X,t;s)-1\bigr)
 =D_{X,t}J^s(X,t).
\]
If $J-\phi$ attains a local maximum at $(X,t)$, then $D_{X,t}\phi(X,t)=D_{X,t}J(X,t)$,
so Step~1 gives $\phi_t(X,t)+|\nabla\phi(X,t)|^2+1=0$ and hence the subsolution inequality.

At a road point $(x,0,t)$, put $s=s^*(x,0,t)$. Applying the same bounds
on each closed half-plane gives
\[
 J_x=J_x^s,\qquad J_t=J_t^s,\qquad J_y^\pm=(J^s)_y^\pm=\pm\frac{s}{2t}.
\]
If $x\ne 0$, \eqref{eq:road-derivatives} and \eqref{eq:root-s} give $B[J]=0$. If $x=0$, then $s^*= 0$ and $B[J]=0$ as well. 

If $J-\phi$ attains a local maximum at $(x,0,t)$, its restriction to the road gives $\phi_x=J_x$, while the one-sided difference quotients in $y$ give
\[
 J_y^+-\phi_y^+\le0,\qquad J_y^--\phi_y^-\ge0.
\]
Thus $\db{\phi_y}\ge\db{J_y}$, so $B[\phi]\le B[J]=0$. At a local minimum of $J-\phi$, the same argument gives $\db{\phi_y}\le\db{J_y}$ and $B[\phi]\ge B[J]=0$. This verifies the viscosity road condition.

\smallskip\noindent\textbf{Step 3. The positive part.}
On $\{J>0\}$, $v=J$ and both viscosity inequalities follow from Step~2. On $\{J<0\}$, $v$ is locally zero and satisfies the obstacle problem. On $\{J=0\}$, the obstacle gives the subsolution inequality, so only the supersolution inequality remains to be verified, i.e. if $v-\phi$ attains a local minimum at $(X,t)$ where $J=0$, then
\begin{align*}
 \phi_t+|\nabla\phi|^2+1 \ge 0, & \text{ if } y\ne 0,\\
 \max\{\phi_t+|\nabla^+\phi|^2+1, \phi_t+|\nabla^-\phi|^2+1, B[\phi]\}\ge 0, & \text{ if } y=0.
\end{align*}

\smallskip\noindent\textbf{Case 1. $y\ne0$.} Write $\xi=(\nabla\phi,\phi_t)$ and $\eta=(\nabla J,J_t)$ at $(X,t)$. For each space-time direction $h\in\bbR^3$, denote the one-sided directional derivative along $h$ by $D_h$. Since $J(X,t)=0$ and $v=\max\{0,J\}$, the local minimum of $v-\phi$ at $(X,t)$ gives
\[
 \xi\cdot h=D_h\phi\le D_hv=\max\{0,D_hJ\}=\max\{0,\eta\cdot h\}.
\]
Applying the same inequality in the direction $-h$ yields
\[
 \min\{0,\eta\cdot h\}\le\xi\cdot h\le\max\{0,\eta\cdot h\}.
\]
For every $h\perp\eta$ we obtain $\xi\cdot h=0$. Since
$J_t=-1-|\nabla J|^2<0$, we have $\eta\ne0$ and hence $\xi=\theta\eta$
for some $\theta\in\bbR$. Taking $h=\eta$ gives
$0\le\theta|\eta|^2\le|\eta|^2$, so $0\le\theta\le1$. Hence
\[
 \phi_t+|\nabla\phi|^2+1
 =1-\theta(1+|\nabla J|^2)+\theta^2|\nabla J|^2
 =(1-\theta)(1-\theta|\nabla J|^2).
\]
At $s=s^*(X,t)$, since $t+as\ge t$ and $J=0$, we have
\[
 |\nabla J|^2
 =\frac{x^2}{4(t+as)^2}+\frac{(|y|+s)^2}{4t^2}
 \le\frac{\varphi^*(X,t)}{t}=1.
\]
Thus both factors are nonnegative since $0\le\theta\le1$.

\smallskip\noindent\textbf{Case 2. $y=0$.}
Applying the argument of Case~1 to the restriction of $v-\phi$ to the road
in the $(x,t)$ variables gives $(\phi_x,\phi_t)=\theta(J_x,J_t)$
for some $\theta\in[0,1]$.
If $B[\phi]\ge0$, the required maximum is nonnegative. Suppose $B[\phi]<0$. Then
\[
 \phi_y^+-\phi_y^->2a\phi_x^2=2a\theta^2 J_x^2.
\]
By reflection across the road we may assume $\phi_y^+>a\theta^2J_x^2$.
At $s=s^*(x,0,t)$, Step~2 gives
\[
 J_x=\frac{x}{2(t+as)},\quad
 J_t=-1-J_x^2-\left(\frac{s}{2t}\right)^2=-1-J_x^2-a^2J_x^4,
\]
where the last equality uses \eqref{eq:root-s}. Moreover, $J=0$ gives
\[
 1=\frac{\varphi^*(x,0,t)}{t}
   =\left(1+\frac{as}{t}\right)J_x^2+\frac{s^2}{4t^2}
   =J_x^2+3a^2J_x^4.
\]
Substituting these identities gives
\begin{align*}
\phi_t+|\nabla^+\phi|^2+1
 &\ge 1-\theta(1+J_x^2+a^2J_x^4)+\theta^2J_x^2+a^2\theta^4J_x^4\\
 &=(1-\theta)^2\bigl[J_x^2+a^2J_x^4(\theta^2+2\theta+3)\bigr]\ge0.
\end{align*}
This proves the supersolution inequality on the road.

\smallskip\noindent\textbf{Step 4. The initial trace.}
At the origin, $J(0,t)=-t$, so $v(0,t)=0$. Fix $X\ne0$ and let
$(Y,\tau)\to(X,0)$ with $\tau>0$. Write $Y=(x,y)$ and $s=s^*(Y,\tau)$.
If $s>0$, \eqref{eq:root-s} gives
\[
 2a^2s^3\le 2(|y|+s)(\tau+as)^2=a\tau x^2.
\]
Thus $s^3\le\tau x^2/(2a)$ in both cases, including $s=0$, and $s\to0$.
Evaluating \eqref{eq:phi} at this minimizer gives
\[
 J(Y,\tau)=\frac{x^2}{4(\tau+as)}+\frac{(|y|+s)^2}{4\tau}-\tau
 \ge\frac{|Y|^2}{4(\tau+as)}-\tau\longrightarrow+\infty.
\]
The same limit holds for $v=\max\{J,0\}$.
\end{proof}

\section{Phase convergence and asymptotic spreading}\label{sec:3}
We prove Theorem~\ref{th:phase} by comparing the upper and lower half-relaxed
limits of $v^\e$ with the explicit solution $v$ from Section~\ref{sec:4}.
The phase estimates give the traces needed for comparison, and viscosity
stability gives the subsolution and supersolution inequalities.
We then derive the limits of $u^\e$ on either side of the front
and prove Theorem~\ref{th:main}.

\subsection{Phase estimates and traces of the half-relaxed limits}
The following estimates for $v^\e$ are proved in Section~\ref{sec:phase-estimate-proof} of Appendix~\ref{sec:A}.

\begin{lemma}[Estimates for the rescaled phase $v^\e$]\label{le:vbdd} Let $v^\e$ be the rescaled phase defined in \eqref{eq:WKB}. Then
\begin{enumerate}
\item For each compact $K\subset\bbR^2\times\bbR_+$, there exists
$C(K)>0$ such that, for all sufficiently small $\e$,
\[
\sup_K |v^\e|\le C(K).
\]
\item There exists $M\ge1$ such that, for every $\e>0$,
\begin{equation}\label{eq:phase-lower}
v^\e(\cdot,t)\ge-\e\log M\quad \forall\ t\ge 0.
\end{equation}
\item For each $\delta>0$, there exist $\lambda>0$, $\sigma\in(0,1)$,
and $\e_0>0$ such that
\begin{equation}\label{eq:phase-cone}
v^\e(X,\delta)<-\e\log\sigma,\quad |X|\le\lambda\delta,\quad 0<\e\le\e_0.
\end{equation}
\item For each $L\ge 1/a$, set $Q_L=1+L^2+a^2L^4$. There exists $C_L>0$
such that, for every $\e>0$,
\begin{equation}\label{eq:phase-away}
v^\e(X,t)\ge L|x|+aL^2|y|-Q_Lt-\e\log C_L,\quad (x,y)\in\bbR^2,\ t\ge0.
\end{equation}
\end{enumerate}
\end{lemma}

With these estimates in hand, define the upper and lower half-relaxed limits by

$$
v^*(X,t)=\limsup_{\substack{\e\to0+\\(Y,\tau)\to(X,t)}}v^\e(Y,\tau),\quad v_*(X,t)=\liminf_{\substack{\e\to0+\\(Y,\tau)\to(X,t)}}v^\e(Y,\tau).
$$
Here $(Y,\tau)$ ranges over $\bbR^2\times[0,\infty)$. By construction,
$v^*$ is upper semicontinuous and $v_*$ is lower semicontinuous.
Lemma~\ref{le:vbdd} and \eqref{eq:phase-lower} give
$0\le v_*\le v^*<\infty$ at every positive time.

\begin{lemma}\label{le:phase-traces}
The half-relaxed limits satisfy the following properties.
\begin{enumerate}
\item For every $t>0$, $v_*(0,t)=v^*(0,t)=0$.
\item For each $X\ne0$, $v_*(X,0)=v^*(X,0)=+\infty$.
\item At the origin, $v_*(0,0)=0$ and $v^*(0,0)=+\infty$.
\end{enumerate}
\end{lemma}
\begin{proof}
For part~(1), fix $t>0$. By Lemma~\ref{le:eou}, \eqref{eq:phase-cone} holds with $\lambda=1/2$ and the same $\sigma$ and $\e_0$ for all $\tau\ge t/2$. Near $(0,t)$ we have $\tau\ge t/2$ and $|Y|\le \tau/2$, so \eqref{eq:phase-lower} and \eqref{eq:phase-cone} give
\[
-\e\log M\le v^\e(Y,\tau)<-\e\log\sigma,\quad 0<\e\le\e_0.
\]
Both bounds tend to zero, proving part~(1).

For part~(2), fix $X\ne0$ and $L\ge1/a$. Since $aL^2\ge L$, taking the lower half-relaxed limit in \eqref{eq:phase-away} at $(X,0)$ gives $v_*(X,0)\ge L|X|$. Letting $L\to\infty$ yields $v^*(X,0)\ge v_*(X,0) = +\infty$.

For part~(3), by \eqref{eq:phase-lower}, $v_*(0,0)\ge0$. On the other hand, since $u_0$ is nonzero, choose $X_0$ with $u_0(X_0)>0$. Then
\[
v^\e(\e X_0,0)=-\e\log u_0(X_0)\to 0,\ \text{as}\ \e\to 0.
\]
For $v^*$, fix any $X\notin\operatorname{supp}u_0$. Then $\e X\to0$ and
$v^\e(\e X,0)=-\e\log u_0(X)=+\infty$, so $v^*(0,0)=+\infty$.
\end{proof}

\subsection{Viscosity stability and proof of Theorem~\ref{th:phase}}
\begin{lemma}[Viscosity stability]\label{le:half-relaxed-stability}
The upper half-relaxed limit $v^*$ is a viscosity subsolution of \eqref{eq:HJs}, and the lower half-relaxed limit $v_*$ is a viscosity supersolution of \eqref{eq:HJs} on $\bbR^2\times\bbR_+$.
\end{lemma}

\begin{proof}
In the field, the viscosity inequalities follow from the standard half-relaxed limit argument applied to \eqref{eq:ve}. At approximating maxima with $v^\e\to v^*>0$, the term $e^{-v^\e/\e}$ tends to zero, while at minima its nonnegativity suffices. Also $v_*\ge0$ by
\eqref{eq:phase-lower}.

Suppose $v^*-\phi$ has a strict local maximum at $(x_0,0,t_0)$ where $v^*>0$. First take $\phi$ piecewise $C^2$ in space and $C^1$ in time up to the road. Choose local maxima of $v^\e-\phi$ approaching $(x_0,0,t_0)$ along which $v^\e\to v^*(x_0,0,t_0)$. If a subsequence lies in one open half-plane, the field argument gives $\phi_t+H(\nabla^\pm\phi)\le0$ at the limit, with the gradient taken from that side. Otherwise the maxima eventually lie on the road, where
\[
 v^\e_x=\phi_x,\qquad v^\e_{xx}\le\phi_{xx},\qquad
 \db{v^\e_y}\le\db{\phi_y}.
\]
The road equation in \eqref{eq:ve} then gives
\[
 B[\phi]\le 2a(v^\e_x)^2-\db{v^\e_y}
          =2a\e v^\e_{xx}\le 2a\e\phi_{xx}.
\]
Passing to the limit gives $B[\phi]\le0$. Thus at least one term in the road minimum is nonpositive.

If $v_*-\phi$ attains a strict local minimum on the road, choose approximating local minima in the same way. A subsequence in one half-plane gives $\phi_t+H(\nabla^\pm\phi)\ge0$ on that side. At road minima the derivative inequalities reverse, giving $B[\phi]\ge2a\e\phi_{xx}$ and hence $B[\phi]\ge0$ in the limit. This proves the required maximum inequality.

The usual strict perturbation and piecewise $C^1$ approximation of the tests by smooth functions on each closed side with a common road trace extend the argument to all tests in Definition~\ref{def:phase-viscosity}.
\end{proof}

We use the time-shift argument of Lemma~\ref{le:singular-shift},
adapted from the proof of \cite[Corollary~A.2]{Henderson2026},
to compare each half-relaxed limit with the explicit solution.

\begin{proof}[Proof of Theorem~\ref{th:phase}]
Let $v$ be the continuous solution from Proposition~\ref{pr:explicit-phase}. By Lemma~\ref{le:half-relaxed-stability}, $v^*$ is a subsolution and $v_*$ is a supersolution. Lemma~\ref{le:phase-traces} gives $v^*(0,\tau)=0$ for $\tau>0$ and $v_*(X,0)=+\infty$ for $X\ne0$. By lower semicontinuity, $v_*(Y,\tau)\to+\infty$ as $(Y,\tau)\to(X,0)$ through positive times for each $X\ne0$. Together with the traces of $v$, these facts allow us to apply Lemma~\ref{le:singular-shift} first to $(v^*,v)$ and then to $(v,v_*)$. For $0<\tau<t$ this gives
\[
 v^*(X,t)\le v(X,t-\tau),\qquad v(X,t+\tau)\le v_*(X,t).
\]
For each fixed $t>0$, letting $\tau\to 0$ and using the continuity of $v$ yields
\[
 v^*(X,t)\le v(X,t)\le v_*(X,t),\qquad X\in\bbR^2,\quad t>0.
\]
Since $v_*\le v^*$ by definition, both half-relaxed limits equal $v$ for $t>0$. Hence $v^\e\to v$ locally uniformly for $t>0$.

Finally, for any other continuous solution $\tilde v$ with the prescribed traces, the same two comparisons give $\tilde v(X,t)\le v(X,t-\tau)$ and $v(X,t+\tau)\le\tilde v(X,t)$. Sending $\tau\to 0$ yields $\tilde v=v$. Thus the unique limit is $v(X,t)=\max\{\varphi^*(X,t)-t,0\}$.
\end{proof}

\begin{remark}
The initial traces at the origin prevent a direct comparison of the two
half-relaxed limits, since $v^*(0,0)=+\infty$ and $v_*(0,0)=0$.
Lemma~\ref{le:singular-shift} gives $v^*(X,t+\tau)\le v_*(X,t)$ for $t,\tau>0$.
Passing to the limit as $\tau\downarrow0$ in this inequality would require
additional regularity of $v^*$, as in \cite[Lemma~4.5]{Henderson2026}.
By comparing each limit with the explicit solution, we place both time
shifts on $v$, whose continuity is already known.
\end{remark}

\subsection{Asymptotic spreading}\label{sec:5}

\begin{lemma}\label{le:density-limit}
Let $u^\e(X,t)=u(X/\e,t/\e)$ and let $v$ be the limiting phase in
Theorem~\ref{th:phase}. As $\e\to0$,
\[
\begin{cases}
u^\e \to 0 &\text{locally uniformly in }\{v>0\},\\
u^\e \to 1 &\text{locally uniformly in }\operatorname{int}\{v=0\}.
\end{cases}
\]
\end{lemma}

\begin{proof}
\smallskip\noindent\textbf{Step 1. Decay outside the front.}
Let $K$ be a compact subset of $\{v>0\}$. By continuity, $m=\min_K v>0$.
By Theorem~\ref{th:phase} and
\eqref{eq:WKB}, for all sufficiently small $\e>0$,
\[
0<\sup_K u^\e\le \mathrm{e}^{-m/(2\e)}\to0.
\]

\smallskip\noindent\textbf{Step 2. Convergence to one inside the front.}
Set $\mathcal O=\operatorname{int}\{v=0\}$. Fix a compact set $K\subset\mathcal O$ and choose $r>0$ so that the closed $r$-neighborhood $K_r$ of $K$ lies in $\mathcal O$. For $(x_0,y_0,t_0)\in K$, set
\[
\rho^\e(x,y,t)=(x-x_0)^2+(y-y_0)^2+(t-t_0)^2-C\e(|y|-|y_0|),\qquad C>2a.
\]
Let $(x_\e,y_\e,t_\e)$ maximize $v^\e-\rho^\e$ on
$\overline{B_r(x_0,y_0,t_0)}$. Comparing with the value at the center gives
\[
(x_\e-x_0)^2+(y_\e-y_0)^2+(t_\e-t_0)^2\le 2\sup_{K_r}|v^\e|+C\e r.
\]
By Theorem~\ref{th:phase}, the right-hand side tends to zero uniformly in $(x_0,y_0,t_0)\in K$. Thus the maximum is attained in the interior of the ball for small $\e$.

The term $-C\e|y|$ ensures that $y_\e\ne0$. Indeed, if $y_\e=0$, the jump of normal derivatives and the tangential second derivative at the maximum give
\[
\db{v^\e_y}\le -2C\e,\qquad v^\e_{xx}\le 2.
\]
On the other hand, the transmission condition in \eqref{eq:ve} gives
\[
\db{v^\e_y}=-2a\bigl(\e v^\e_{xx}-(v^\e_x)^2\bigr)\ge -4a\e,
\]
contradicting $C>2a$. We may therefore use the field equation in \eqref{eq:ve} at $(x_\e,y_\e,t_\e)$ to obtain
\[
u^\e(x_\e,y_\e,t_\e)-1
\ge \rho^\e_t-\e\Delta\rho^\e+|\nabla\rho^\e|^2
\ge 2(t_\e-t_0)-4\e.
\]
By maximality and the reverse triangle inequality,
\begin{align*}
v^\e(x_\e,y_\e,t_\e)-v^\e(x_0,y_0,t_0)
&\ge\rho^\e(x_\e,y_\e,t_\e)\\
&\ge |y_\e-y_0|^2-C\e|y_\e-y_0|\ge -C^2\e^2/4.
\end{align*}
Hence \eqref{eq:WKB} yields
\[
u^\e(x_0,y_0,t_0)\ge \mathrm{e}^{-C^2\e/4}u^\e(x_\e,y_\e,t_\e)\ge 1-o(1)
\]
uniformly for $(x_0,y_0,t_0)\in K$. The upper bound in Lemma~\ref{le:eou} now gives uniform convergence to one on $K$.
\end{proof}

\begin{proof}[Proof of Theorem~\ref{th:main}]
Fix $\nu\in(0,1)$. Since $\Omega$ is convex and contains the origin in its interior, $(1-\nu)\overline{\Omega}\subset\Omega$ and
$\overline{\Omega}\subset(1+\nu)\Omega$.

\smallskip\noindent\textbf{Step 1. Proof of \eqref{eq:v}.}
Choose $R$ as in Lemma~\ref{le:far-field}, increasing it if necessary
so that $(1+\nu)\overline{\Omega}\subset B_R(0)$. Since the zero set of
$v(\cdot,1)$ is $\overline{\Omega}$, the set
\[
\bigl(\overline{B_R(0)}\setminus(1+\nu)\Omega\bigr)\times\{1\}
\]
is a compact subset of $\{v>0\}$. Applying Lemma~\ref{le:density-limit} on this set and Lemma~\ref{le:far-field} for $|X|\ge R$, we obtain
\[
\lim_{\e\to0}\sup_{X\notin(1+\nu)\Omega}u^\e(X,1)=0.
\]
Taking $\e=1/t$ and using $u^{1/t}(X,1)=u(tX,t)$ gives \eqref{eq:v}.

\smallskip\noindent\textbf{Step 2. Proof of \eqref{eq:p}.}
By \eqref{eq:phi} and the explicit formula for $v$,
$(1-\nu)\overline{\Omega}\times\{1\}$ is a compact subset of
$\operatorname{int}\{v=0\}$. Lemma~\ref{le:density-limit} therefore gives
\[
\lim_{\e\to0}\sup_{X\in(1-\nu)\Omega}|u^\e(X,1)-1|=0.
\]
Taking $\e=1/t$ yields \eqref{eq:p}.
\end{proof}

\section{Variational representation and optimal paths}\label{sec:6}
We compute $J$ and the optimal paths by first fixing the total local time
$s$ on the road. We then derive the horizontal spreading speed from the
road Hamiltonian and discuss the biological interpretation of the paths.

\subsection{A variational representation and local time}\label{sec:local-time}
Fix $X=(x,y)$ and $t>0$. Consider triples $(\gamma,\eta,\ell)$ consisting of an absolutely continuous path $\gamma=(\gamma_1,\gamma_2)$ from $0$ to $X$ on $[0,t]$, a velocity control $\eta\in L^2(0,t;\bbR^2)$ and a nonnegative control $\ell\in L^1(0,t)$. We require, a.e.,
\[
\ell=0\ \text{on }\{\gamma_2\ne0\},\qquad
\dot\gamma=\eta\ \text{on }\{\ell=0\},\qquad
|\eta_2-\dot\gamma_2|=\ell.
\]
The absolute value allows for the two opposite normal directions at the road.
Since $\dot\gamma_2=0$ a.e.\ on $\{\gamma_2=0\}$, we have
$\ell=|\eta_2|$ a.e.\ there and hence $\ell\in L^2(0,t)$.
The function
\[
\Lambda(\tau):=\int_0^\tau\ell(r)\,\mathrm dr
\]
is nondecreasing and increases only when the trajectory lies on the road.
We interpret $\Lambda$ as a deterministic analogue of local time on the road and $\ell$ as its rate of accumulation.

Assign to each admissible triple the action
\[
\mathcal A(\gamma,\eta,\ell)
=\int_0^t\left[
\frac{|\eta|^2}{4}-1
+\dso_{\{\ell>0\}}\frac{(\dot\gamma_1-\eta_1)^2}{4a\ell}
\right]\mathrm d\tau.
\]
The last term represents the cost of additional tangential motion on the
road and is defined to be zero when $\ell=0$. We allow the action to take
the value $+\infty$. Define the value function by
\[
J(X,t)=\inf_{\gamma,\eta,\ell}\mathcal A(\gamma,\eta,\ell).
\]
Theorem~\ref{th:optimal-paths} below identifies this value with the
function $J$ in Section~\ref{sec:4}.

\begin{theorem}\label{th:control-viscosity}
The minimum action $J$ is a continuous viscosity solution of
\[
\begin{cases}
J_t+|\nabla J|^2+1=0,& y\ne0,\ t>0,\\
\db{J}=0,\quad \db{J_y}=2aJ_x^2,& y=0,\ t>0.
\end{cases}
\]
We use the min/max tests of Definition~\ref{def:phase-viscosity} on the road.
Since there is no obstacle, both tests apply regardless of the sign of $J$.
\end{theorem}

\begin{proof}[Outline of proof]
We follow the dynamic programming argument of Barles, Ishii, and Mitake
\cite{Barles2012}. Two features of the road require modifications.
First, the two half-planes have opposite outward normals, so we write
\[
B[\phi]=B_+(\nabla^+\phi)+B_-(\nabla^-\phi),
\]
where $B_\pm(p)=ap_1^2\mp p_2$. Second, the quadratic dependence on $p_1$
violates the global Lipschitz assumption on the boundary operator in \cite{Barles2012}.
The explicit form of $B_\pm$ allows us to select a reflection direction at each contact point.
The Legendre transforms of $H$ and $B_\pm$ are, respectively,
\[
L(q)=\frac{|q|^2}{4}-1,\qquad
G_\pm(q_1,q_2)=
\begin{cases}
q_1^2/(4a),&q_2=\mp1,\\
+\infty,&\text{otherwise}.
\end{cases}
\]
For forward paths, the integrand $\mathcal L$ of $\mathcal A$ is
\[
\mathcal L=L(\eta)+\dso_{\{\ell>0\}}\,\ell\,
G_\pm\!\left(\frac{\dot\gamma-\eta}{\ell}\right),
\]
where $\dot\gamma_2-\eta_2=\mp\ell$ determines the sign when $\ell>0$, and the boundary term is zero when $\ell=0$.

By the dynamic programming principle, for any admissible triple on $[t-h,t]$ with $\gamma(t)=X$, we have
\[
J(X,t)\le J(\gamma(t-h),t-h)+\int_{t-h}^t\mathcal L\,\mathrm d\tau,
\qquad 0<h<t,
\]
with equality along an optimal triple. Existence of such a triple and continuity of $J$ follow from the independent calculation in Theorem~\ref{th:optimal-paths}. In the field the standard argument applies. We detail the two road tests.

\smallskip\noindent\textbf{Subsolution.}
Suppose $J-\phi$ has a local maximum at $(x,0,t)$. Assume for contradiction that the subsolution inequality fails there, so that
\[
\phi_t+H(\nabla^\pm\phi)>0,\quad B[\phi]>0.
\]
Since at least one of the two terms in $B[\phi]$ is positive, we may assume by reflection that $B_+(p)>0$ for $p=\nabla^+\phi(x,0,t)$. For sufficiently small $h>0$, choose constant controls on $[t-h,t]$ and prescribe the endpoint $\gamma(t)=(x,0)$. Set
\[
\eta=2p,\quad \ell=2\max\{p_2,0\},\quad
\dot\gamma=\eta+\ell D B_+(p),
\]
where $D B_+(p)=(2ap_1,-1)$. Since $\dot\gamma_2=\min\{2p_2,0\}$, the path lies in the closed upper half-plane and stays on the road when $\ell>0$. By the local maximality of $J-\phi$ and the dynamic programming principle,
\[
\phi(x,0,t)-\phi(\gamma(t-h),t-h)
\le J(x,0,t)-J(\gamma(t-h),t-h)\le h\mathcal L.
\]
Dividing by $h$ and letting $h\to0^+$ gives
$\phi_t+p\cdot\dot\gamma\le\mathcal L$. Our choice of controls attains equality in Fenchel's inequality for each active term. Hence
\[
0<\phi_t+H(p)\le\phi_t+H(p)+\ell B_+(p)
=\phi_t+p\cdot\dot\gamma-\mathcal L\le0.
\]
This contradiction proves the subsolution inequality.

The construction uses $D B_+$ only at the test gradient $p$, so it requires no global Lipschitz bound on $B_+$.

\smallskip\noindent\textbf{Supersolution.}
Suppose $J-\phi$ has a local minimum at $(x,0,t)$. Assume for contradiction
that the supersolution inequality fails there, so that
\[
\phi_t+H(\nabla^\pm\phi)<0,\quad B[\phi]<0.
\]
By reflection we may assume $B_+(\nabla^+\phi)<0$ at the contact point.
By continuity, there exists $\delta>0$ such that, in a neighborhood of
$(x,0,t)$, $\phi_t+H(\nabla^\pm\phi)\le-\delta$ on the respective closed
half-planes and $B_+(\nabla^+\phi)<0$ on the road.

Let $(\gamma,\eta,\ell)$ be an optimal triple with $\gamma(t)=(x,0)$.
For sufficiently small $h>0$, $(\gamma(\tau),\tau)$ lies in this
neighborhood for $\tau\in[t-h,t]$. By the local minimality of $J-\phi$
and the dynamic programming principle,
\[
\phi(x,0,t)-\phi(\gamma(t-h),t-h)
\ge J(x,0,t)-J(\gamma(t-h),t-h)=\int_{t-h}^t\mathcal L\,\mathrm d\tau.
\]
Evaluate all derivatives of $\phi$ at $(\gamma(\tau),\tau)$.
In the field, $\ell=0$ and $\dot\gamma=\eta$, so Fenchel's inequality gives
\[
\mathcal L-\frac{\mathrm d}{\mathrm d\tau}\phi(\gamma(\tau),\tau)
\ge -\phi_t-H(\nabla\phi)\ge\delta.
\]
On the road, $\dot\gamma_2=0$ and $|\eta_2|=\ell$ a.e.
Taking $\eta_2=\ell$ there preserves admissibility and the cost.
With $p=\nabla^+\phi$, Fenchel's inequality gives
\begin{align*}
L(\eta)&\ge p\cdot\eta-H(p),\\
\ell G_+\!\left(\frac{\dot\gamma-\eta}{\ell}\right)
&\ge p\cdot(\dot\gamma-\eta)-\ell B_+(p)\qquad(\ell>0).
\end{align*}
When $\ell=0$, both the boundary cost and $\dot\gamma-\eta$ vanish. Since $\dot\gamma_2=0$ a.e.\ on the road, the chain rule uses only the tangential and time derivatives there. Hence
\[
\mathcal L-\frac{\mathrm d}{\mathrm d\tau}\phi(\gamma(\tau),\tau)
\ge -\phi_t-H(p)-\ell B_+(p)\ge\delta.
\]
Integrating over $[t-h,t]$ and using the preceding dynamic programming estimate yields
\[
0<\delta h\le\int_{t-h}^t\mathcal L\,\mathrm d\tau
-\phi(x,0,t)+\phi(\gamma(t-h),t-h)\le0.
\]
This contradiction proves the supersolution inequality.
\end{proof}

\subsection{The explicit value and optimal paths}\label{sec:optimal-paths}
By computing the least action for each prescribed total local time $s$,
we recover the formula of Chen, He, and Wang \cite{Chen2023} directly
from the control problem, independently of their construction of the
fundamental solution.

\begin{theorem}\label{th:optimal-paths}
For $X=(x,y)\in\bbR^2$ and $t>0$, the infimum is attained and
\begin{equation}\label{eq:optimal-value}
J(X,t)=\min_{s\ge0}
\left\{\frac{x^2}{4(t+as)}+\frac{(|y|+s)^2}{4t}\right\}-t
=\varphi^*(X,t)-t.
\end{equation}
The minimizer $s^*$ is unique and equals the total local time of every optimal triple. The optimal path $\gamma$ is unique, and the local time
rate $\ell$ is uniquely determined a.e.

\smallskip\noindent\textup{(i)} If $ax^2\le 2t|y|$, then $s^*=0$,
$\ell=0$ a.e., and $\gamma(\tau)=\tau X/t$ for $0\le\tau\le t$.

\smallskip\noindent\textup{(ii)} If $ax^2>2t|y|$, then $s^*$ is the unique
positive solution of
\[
2(|y|+s^*)(t+as^*)^2=atx^2.
\]
Starting at the origin, the optimal path follows the road to $(x_0,0)$
at time $t_0$, where
\[
t_0=\frac{ts^*}{|y|+s^*},\qquad
x_0=\frac{x(t_0+as^*)}{t+as^*}.
\]
It then continues along a straight segment to $X$. Explicitly,
\[
\gamma(\tau)=
\begin{cases}
\displaystyle\left(\frac{x\tau}{t+as^*}
\left(1+\frac{a(|y|+s^*)}{t}\right),0\right),
&0\le\tau\le t_0,\\[1em]
\displaystyle\left(\frac{x(\tau+as^*)}{t+as^*},
\operatorname{sgn}(y)\frac{|y|+s^*}{t}(\tau-t_0)\right),
&t_0<\tau\le t.
\end{cases}
\]
The local time rate is $\ell=(|y|+s^*)/t$ on $(0,t_0)$ and zero on
$(t_0,t)$, a.e. If $y=0$, then $t_0=t$ and the entire
path lies on the road.
\end{theorem}

\begin{proof}
\noindent\textbf{Step 1. A lower bound at fixed local time.}
Fix a path $\gamma$ and a control $\ell$ as in Section~\ref{sec:local-time}. Since $\ell\dot\gamma_2=0$ a.e., the normal constraint fixes $|\eta_2|=|\dot\gamma_2|+\ell$. For $\ell>0$ we minimize $\eta_1^2/4+(\dot\gamma_1-\eta_1)^2/(4a\ell)$ over $\eta_1$. For $\ell=0$ we must have $\eta=\dot\gamma$. In both cases a pointwise minimizer is
\[
\eta_1=\frac{\dot\gamma_1}{1+a\ell},\qquad
\eta_2=\dot\gamma_2+\ell.
\]
This choice belongs to $L^2(0,t;\bbR^2)$ whenever the reduced cost is finite, since
\[
|\eta|^2\le\frac{\dot\gamma_1^2}{1+a\ell}+(|\dot\gamma_2|+\ell)^2.
\]
Substituting into the action gives
\begin{equation}\label{eq:path-action}
J(X,t)=\inf_{\gamma,\ell}\int_0^t
\left[\frac{\dot\gamma_1^2}{4(1+a\ell)}
+\frac{(|\dot\gamma_2|+\ell)^2}{4}-1\right]\,\mathrm d\tau .
\end{equation}

Fix $s=\Lambda(t)=\int_0^t\ell(\tau)\,\mathrm d\tau$. Applying the
Cauchy--Schwarz inequality to the two terms in \eqref{eq:path-action} and noting that $\gamma(t)=(x,y)$, we obtain
\begin{align*}
\int_0^t\frac{\dot\gamma_1^2}{1+a\ell}\,\mathrm d\tau
&\ge \frac{\bigl(\int_0^t\dot\gamma_1\,\mathrm d\tau\bigr)^2}
{\int_0^t(1+a\ell)\,\mathrm d\tau}=\frac{x^2}{t+as},\\
\int_0^t(|\dot\gamma_2|+\ell)^2\,\mathrm d\tau
&\ge \frac1t\left(\int_0^t|\dot\gamma_2|\,\mathrm d\tau+s\right)^2
\ge \frac{(|y|+s)^2}{t}.
\end{align*}
Thus every admissible triple with total local time $s$ satisfies
\[
\mathcal A(\gamma,\eta,\ell)\ge
\frac{x^2}{4(t+as)}+\frac{(|y|+s)^2}{4t} - t.
\]

\smallskip\noindent\textbf{Step 2. Attainment of the lower bound.}
For $s=0$, take $\gamma(\tau)=\tau X/t$, $\eta=X/t$ and $\ell=0$.
For $s>0$, take the path in \textup{(ii)} with $s$ in place of $s^*$, so that
\[
t_0=\frac{ts}{|y|+s},\qquad x_0=\frac{x(t_0+as)}{t+as}.
\]
Choose
\[
\ell(\tau)=\frac{|y|+s}{t}\,\dso_{(0,t_0)}(\tau),\qquad
\eta(\tau)=
\begin{cases}
\displaystyle\left(\frac{x}{t+as},\frac{|y|+s}{t}\right),&0<\tau<t_0,\\[0.8em]
\dot\gamma(\tau),&t_0<\tau<t.
\end{cases}
\]
Since $\Lambda(t)=t_0(|y|+s)/t=s$, the horizontal displacement on the road is
\[
\frac{xt_0}{t+as}\left(1+\frac{a(|y|+s)}{t}\right)
=\frac{x(t_0+as)}{t+as}=x_0.
\]
Thus the segments meet at $(x_0,0)$, and $(t-t_0)(|y|+s)/t=|y|$ gives $\gamma(t)=X$. The triple is admissible and satisfies
\[
\dot\gamma_1=(1+a\ell)\frac{x}{t+as},\qquad
|\dot\gamma_2|+\ell=\frac{|y|+s}{t}\quad\text{a.e. on }(0,t).
\]
It follows that
\begin{align*}
\mathcal A(\gamma,\eta,\ell)
&=\frac14\int_0^t\left[(1+a\ell)\frac{x^2}{(t+as)^2}
+\frac{(|y|+s)^2}{t^2}\right]\mathrm d\tau - t\\
&=\frac{x^2}{4(t+as)}+\frac{(|y|+s)^2}{4t} - t.
\end{align*}
This proves that the lower bound is sharp for every $s\ge0$.

\smallskip\noindent\textbf{Step 3. Minimization over the total local time.}
By Steps~1 and~2, it remains to minimize $\varphi(X,t;s)-t$ over $s\ge0$.
As in the elementary calculation of Chen, He, and Wang \cite[Lemma~2.1]{Chen2023},
the strictly convex function $\varphi(X,t;\cdot)$ has a unique minimizer.
Since $\partial_s\varphi(X,t;0)=(2t|y|-ax^2)/(4t^2)$, the minimizer is
$s^*=0$ in case \textup{(i)} and is the positive root in \textup{(ii)} otherwise.
This proves \eqref{eq:optimal-value} and forces every optimal triple to have $\Lambda(t)=s^*$.
Taking $s=s^*$ in Step~2 gives the stated path.
Continuity of $J$ for $t>0$ follows from that of $s^*(X,t)$ established in Step~1 of the proof of Proposition~\ref{pr:explicit-phase}.

\smallskip\noindent\textbf{Step 4. Uniqueness of the optimal path.}
Every optimal triple attains equality in all the estimates of Step~1 with $s=s^*$. Equality in the two Cauchy--Schwarz inequalities gives
\[
\frac{\dot\gamma_1}{1+a\ell}=\frac{x}{t+as^*},\qquad
|\dot\gamma_2|+\ell=\frac{|y|+s^*}{t}
\quad\text{a.e. on }(0,t).
\]
Moreover, $\int_0^t|\dot\gamma_2|\,\mathrm d\tau=|y|=|\int_0^t\dot\gamma_2\,\mathrm d\tau|$.
Thus $\dot\gamma_2$ has a fixed sign a.e., so $\gamma_2$ is monotone.
If $s^*=0$, then $\ell=0$ a.e.\ and these identities give $\dot\gamma=X/t$ a.e., proving \textup{(i)}.

Suppose $s^*>0$. Since $\gamma_2(0)=0$ and $\gamma_2$ is continuous and monotone, there exists $r\in[0,t]$ such that
\[
\{\tau\in[0,t]:\gamma_2(\tau)=0\}=[0,r].
\]
On $[0,r]$ we have $\dot\gamma_2=0$ a.e., hence $\ell=(|y|+s^*)/t$ a.e. Since $\ell=0$ a.e.\ on $(r,t)$, we obtain
\[
s^*=\Lambda(t)=\int_0^r\ell(\tau)\,\mathrm d\tau
=\frac{|y|+s^*}{t}r,\qquad
r=\frac{ts^*}{|y|+s^*}=t_0.
\]
On $(t_0,t)$ we have
\[
\dot\gamma_2=\operatorname{sgn}(y)\frac{|y|+s^*}{t}\quad\text{a.e.}
\]
This uniquely determines both $\ell$ and $\dot\gamma$ a.e., and hence the optimal path.
\end{proof}

\begin{remark}[Uniqueness of the optimal triple]\label{rm:optimal-triple} The optimal triple $(\gamma,\eta,\ell)$ is unique up to equality of the controls a.e.\ if and only if $s^*=0$. In this case, $\ell=0$ and $\eta=\dot\gamma=X/t$ a.e.

Suppose $s^*>0$. Theorem~\ref{th:optimal-paths} determines $\gamma$ and $\ell$ uniquely. Equality in the minimization over $\eta_1$ in Step~1 forces $\eta_1=\dot\gamma_1/(1+a\ell)=x/(t+as^*)$ a.e. On the road, $\dot\gamma_2=0$ and $\ell=(|y|+s^*)/t$, so $|\eta_2|=\ell$. Thus all optimal controls $\eta$ are of the form
\[
\eta(\tau)=
\begin{cases}
\displaystyle\left(\frac{x}{t+as^*},\varepsilon(\tau)\frac{|y|+s^*}{t}\right),
&0<\tau<t_0,\\[0.8em]
\dot\gamma(\tau),&t_0<\tau<t,
\end{cases}
\]
where $\varepsilon:(0,t_0)\to\{-1,1\}$ is any measurable function. Every such choice gives the same action since the integrand depends on $\eta_2$ only through $\eta_2^2$. In a one-sided formulation on the closed upper half-plane, the forward convention $\eta_2=\dot\gamma_2+\ell$ fixes $\eta_2=\ell$ on the road and hence determines the entire optimal triple uniquely.
\end{remark}

\begin{figure}[htb]
\centering
\begin{tikzpicture}[front diagram]
  \draw[axis] (-4.17,0)--(4.49,0) node[right] {$x$};
  \draw[axis] (0,-.21)--(0,2.52) node[right] {$y$};
  \draw[guide,domain=-1.07:1.07,samples=65] plot (\x,{2*\x*\x});
  \draw[front] \upperfront;
  \draw[route] (0,0)--(-.61803,1.90211);
  \draw[route] (0,0)--(1.70875,0)--(2.30121,1.00286)
    node[above right] {$s^*>0$};
  \fill (0,0) circle (1.1pt) (1.70875,0) circle (1.3pt);
  \node[below] at (1.70875,-.06) {$(x_0,0)$};
  \node[above] at (-.77,2.31) {$s^*=0$};
  \node at (-2.09,.47) {$t\Omega$};
\end{tikzpicture}
\caption{Optimal paths to the front. Below the dashed parabola $ax^2=2ty$,
the optimal path first follows the road.}
\label{fig:op}
\end{figure}
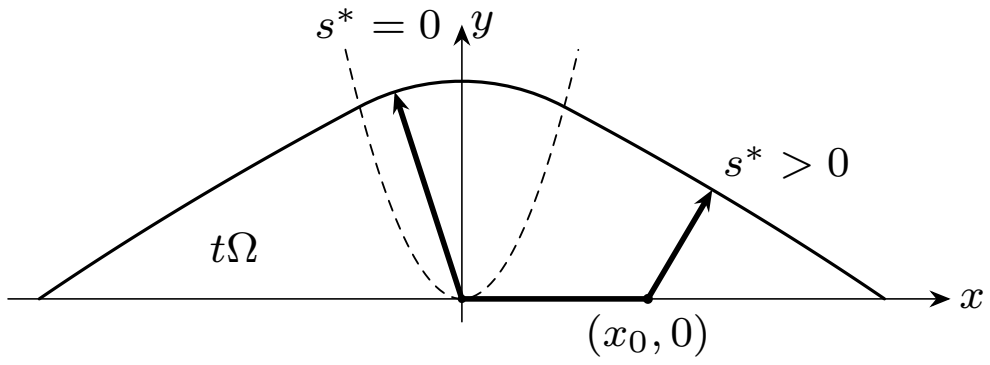

Figure~\ref{fig:op} illustrates the two cases of Theorem~\ref{th:optimal-paths}. When $s^*>0$, the time spent on the road by the optimal path above and its accumulated local time satisfy
\[
T_\Gamma=\int_0^t\dso_{\{\gamma_2(\tau)=0\}}\,\mathrm d\tau
=t_0=\frac{ts^*}{|y|+s^*},\qquad
\Lambda(t)=\frac{|y|+s^*}{t}T_\Gamma=s^*.
\]
Along the optimal path, local time accumulates at a constant rate $(|y|+s^*)/t$ while the trajectory remains on the road. At $t=1$, the horizontal coordinate takes the particularly simple form
\[
\gamma_1(\tau)=x\,\frac{\tau+a\Lambda(\tau)}{1+as^*},
\qquad 0\le\tau\le1.
\]

\subsection{The road Hamiltonian and horizontal spreading}
Following Henderson and Lam \cite{Henderson2026}, we distinguish motion along the road from motion in the field. Write $p$ for the tangential momentum and $p_i$ for the normal momentum in branch $i$, with the normal coordinate increasing away from the road. By Appendix~\ref{sec:appA}, the junction Hamiltonian is
\[
F_A(p,p_1,p_2)=\max\{H_{\mathrm r}(p),H_1^-(p,p_1),H_2^-(p,p_2)\},
\]
where $H_{\mathrm r}(p)=A_L(p)=H(p,ap^2)$. The local time rate in \eqref{eq:path-action} arises naturally from the quartic term in $H_{\mathrm r}$. Indeed,
\begin{align*}
H_{\mathrm r}(p)
&=1+p^2+a^2p^4\\
&=1+p^2+\max_{\ell\ge0}\left\{a\ell p^2-\frac{\ell^2}{4}\right\}.
\end{align*}
Completing the square in $p$ gives, for $p,q\in\bbR$ and $\ell\ge0$,
\[
pq-H_{\mathrm r}(p)\le \frac{q^2}{4(1+a\ell)}+\frac{\ell^2}{4}-1.
\]
Equality holds precisely when $\ell=2ap^2$ and $q=2(1+a\ell)p$.
For each $q$, these conditions determine $p$ uniquely through
$q=H_{\mathrm r}'(p)=2p+4a^2p^3$. Hence
\begin{equation}\label{eq:road-lagrangian}
L_{\mathrm r}(q)=\max_{p\in\bbR}\{pq-H_{\mathrm r}(p)\}
=\min_{\ell\ge0}
\left\{\frac{q^2}{4(1+a\ell)}+\frac{\ell^2}{4}-1\right\}.
\end{equation}
The minimizing $\ell$ depends continuously on $q$ and satisfies $\ell^2/4\le L_{\mathrm r}(q)+1$.
Thus the pointwise minimizer on the road is admissible for every path of finite cost, and \eqref{eq:path-action} becomes
\begin{equation}\label{eq:flux-action}
J(X,t)=\min_\gamma\left\{
\int_{\{\gamma_2\ne0\}}L(\dot\gamma)\,\mathrm d\tau
+\int_{\{\gamma_2=0\}}L_{\mathrm r}(\dot\gamma_1)\,\mathrm d\tau
\right\}.
\end{equation}
As in Henderson and Lam \cite[Eq.~(1.29)]{Henderson2026}, we may adapt the dynamic programming argument of Imbert and Monneau \cite[proof of Theorem~6.4]{Imbert2017a} to see that the value in \eqref{eq:flux-action} is a flux-limited solution for $t>0$. It satisfies the field equation of Theorem~\ref{th:control-viscosity} and
\[
J_t+F_A(J_x,J_y^+,-J_y^-)=0\quad\text{on }\Gamma.
\]
By Proposition~\ref{pr:explicit-phase} and Theorem~\ref{th:viscosity-to-flux-limited}, the phase $v=\max\{0,J\}$ satisfies the flux-limited obstacle problem \eqref{eq:f}, \eqref{eq:FL} in the coordinates of \eqref{eq:trans}.

The variational formula \eqref{eq:flux-action} has the same unique optimal path as in Theorem~\ref{th:optimal-paths}. In particular, the optimal path to $(ct,0)$ travels along the road at constant velocity $c$, so $J(ct,0,t)=tL_{\mathrm r}(c)$.
For $c\ge0$, Legendre duality gives
\[
J(ct,0,t)\le0
\quad\Longleftrightarrow\quad
cp\le H_{\mathrm r}(p)\quad\text{for all }p>0.
\]
The horizontal spreading speed is the largest such $c$. Hence, as in \cite[Proposition~2.4]{Henderson2026},
\begin{equation}\label{eq:horizontal-speed}
R(0)=\min_{p>0}\frac{H_{\mathrm r}(p)}{p}
=\min_{p>0}\left(\frac1p+p+a^2p^3\right).
\end{equation}
The unique minimizer $p_*>0$ satisfies $p_*^2+3a^2p_*^4=1$, so
\[
p_*^2=\frac{\sqrt{1+12a^2}-1}{6a^2}<1.
\]
At the minimum, $p_*H_{\mathrm r}'(p_*)=H_{\mathrm r}(p_*)$. Hence
\[
R(0)=H_{\mathrm r}'(p_*)=\frac{\sqrt{6}}{3a}\sqrt{\sqrt{1+12a^2}-1}
\left(1+\frac{\sqrt{1+12a^2}-1}{3}\right).
\]
This is precisely the horizontal speed $R_*(0)$ obtained by Chen, He, and Wang \cite[Eq.~(2.11)]{Chen2023}. Since $p_*+1/p_* > 2$, \eqref{eq:horizontal-speed} gives $R(0)>2$ for every $a>0$. Differentiating at the minimum yields $\mathrm dR(0)/\mathrm da=2ap_*^3>0$. As $a\to\infty$, the explicit formulas above give
\[
p_*\sim\frac{1}{3^{1/4}\sqrt a},
\qquad
R(0)\sim\frac{4}{3^{3/4}}\sqrt a.
\]

At $(R(0)t,0)$, Legendre duality gives $J_x=L_{\mathrm r}'(R(0))=p_*$, while symmetry and the boundary condition give $J_y^+=ap_*^2$.
Hence the angle $\theta_1$ between the outward normal $\nabla^+J$ and the positive $x$-axis satisfies
\[
\tan\theta_1=\frac{J_y^+}{J_x}=ap_*,
\qquad
\tan^2\theta_1=\frac{\sqrt{1+12a^2}-1}{6},
\]
in agreement with Chen, He, and Wang \cite[Eq.~(2.10)]{Chen2023}.

\subsection{Biological interpretation}
\label{sec:biological-interpretation}
The Wentzell boundary condition in \eqref{eq:EBC} models the extra tangential diffusion that individuals experience on the road.
In the variational formula \eqref{eq:path-action}, the factor $1+a\ell$ plays the role of a horizontal diffusivity. Integrating along a path gives
\[
\int_0^t(1+a\ell(\tau))\,\mathrm d\tau=t+a\Lambda(t).
\]
The term $t$ represents ordinary diffusion throughout the motion.
The additional contribution $a\Lambda(t)$ is proportional to the local time accumulated on the road.
As \eqref{eq:optimal-value} shows, accumulating more local time makes a given nonzero horizontal displacement less costly but increases the normal cost.

For a point $X$ on the asymptotic front $t\partial\Omega$, the identity $J(X,t)=0$ means that population growth at low density exactly balances the minimum dispersal cost.
The optimal path can thus be viewed as the macroscopic route by which the population spreads from the origin to $X$.

Setting $s=0$ in \eqref{eq:optimal-value} gives the cost $|X|^2/(4t)$ of reaching $X$ by ordinary diffusion alone.
For a front point on the classical Fisher--KPP circle $|X|=2t$, this cost equals $t$, so the straight path is optimal.
For a front point beyond the circle, this cost exceeds $t$, so $s^*>0$.
The optimal path then follows the road before entering the field, or stays on the road throughout if $y=0$ (Theorem~\ref{th:optimal-paths} and Figure~\ref{fig:op}).
Thus the road enhances spreading precisely in the directions for which the optimal path accumulates positive local time.

\begin{appendices}
\section{Comparison principle}\label{sec:appA}

The difficulty in comparing viscosity subsolutions and supersolutions of \eqref{eq:HJs} arises at the road. If $v$ is a subsolution and $v-\phi$ attains a local maximum at $(x,0,t)$ with $t>0$ and $v(x,0,t)>0$, then
\[
\min\{\phi_t+H(\nabla^+\phi),\phi_t+H(\nabla^-\phi),
       B[\phi]\}\le0\quad\text{at }(x,0,t).
\]
If $v$ is a supersolution and $v-\phi$ attains a local minimum at
$(x,0,t)$ with $t>0$, then
\[
\max\{\phi_t+H(\nabla^+\phi),\phi_t+H(\nabla^-\phi),
       B[\phi]\}\ge0\quad\text{at }(x,0,t).
\]
Each inequality can hold through either field operator or through the transmission operator. The subsolution and supersolution inequalities may therefore involve different operators at their respective test points.

We use critical normal slopes to convert both inequalities to tests
involving the same flux-limited operator \cite{Imbert2017a,Imbert2017b,Imbert2017c}.
This allows us to apply the vertex test function of Imbert and Monneau
\cite{Imbert2017b} to compare the two functions across the road.

In this appendix, $J$ denotes the junction obtained by identifying
the boundaries of two copies of the closed half-plane,
\[
J_i=\{(x',x_i):x'\in\bbR,\ x_i\ge0\},\qquad
J_i^*=\{(x',x_i)\in J_i:x_i>0\},\quad i=1,2.
\]
Thus $J=J_1\cup J_2$ and $J_1\cap J_2=\Gamma$. The coordinates $x_1=y$
and $x_2=-y$ increase away from the road on their respective branches.
In these coordinates, \eqref{eq:HJs} becomes
\begin{align}
    \min\left\{w,\,w_t+H_i(w_{x'},w_{x_i})\right\}=0, &\ (X,t)\in J_i^*\times\bbR_+,\label{eq:f}\\
   L(w_{x'},w_{x_1},w_{x_2})=0, &\ (X,t)\in \Gamma\times\bbR_+,\nonumber
\end{align}
where $L$ denotes the junction operator in this appendix and
\begin{align*}
    H_i(p',p_i)&=H(p',p_i)=(p')^2+p_i^2+1,\qquad i=1,2,\\
    L(p',p_1,p_2)&=2a(p')^2-p_1-p_2.
\end{align*}

Let $H_i^-$ denote the non-increasing part of $H_i$. Then we have
$$
H_i^-(p',p_i)=(p')^2+(p_i^-)^2+1,
$$
where $p_i^-=\min\{p_i,0\}$. To compute the effective flux limiter
\cite[Definition~1.7]{Imbert2017c}, take the nonnegative normal slopes
at a common Hamiltonian level. Since the two branch Hamiltonians coincide,
these slopes are equal. The equation $L(p',p_1,p_2)=0$ then gives
$p_1=p_2=a(p')^2$, including the case $p'=0$. Thus
\[
A_L(p')=H(p',a(p')^2)=1+(p')^2+a^2(p')^4.
\]
We next introduce the function
$$
F_A(p',p_1,p_2)=\max\left\{A_L(p'),\,\max_{i}\{H_i^-(p',p_i)\}\right\},
$$
the explicit form of which is given by
$$
F_A(p',p_1,p_2)=\begin{cases}
    \left(1+a^2(p')^2\right)(p')^2+1, &p_1,p_2\ge -a(p')^2,\\
    (p')^2+p_1^2+1, &p_1\le p_2,\quad p_1<-a(p')^2,\\
    (p')^2+p_2^2+1, &p_2<p_1,\quad p_2<-a(p')^2.
\end{cases}
$$
Now consider the following flux-limited condition on $\Gamma$:
\begin{equation}\label{eq:FL}
    \min\{w,w_t+F_A(w_{x'},w_{x_1},w_{x_2})\}=0,\quad (X,t)\in \Gamma\times\bbR_+.
\end{equation}
We use the following viscosity tests for \eqref{eq:f} and \eqref{eq:FL}.

\begin{definition}
First, we introduce the space of test functions on $J\times \bbR_+$:
$$
\mathcal{J}^1=\left\{\phi\in C(J\times \bbR_+):\; \phi\big|_{J_i\times\bbR_+}\text{ is } C^1\right\}.
$$
Let $w:J\times \bbR_+ \to \mathbb{R}$ be a given function.

\begin{enumerate}
\item 
We say $w$ is a flux-limited subsolution of \eqref{eq:f} and \eqref{eq:FL} if $w$ is upper semicontinuous on $J\times\bbR_+$ and, whenever $w-\phi$ attains a local maximum at $(X,t)\in J\times\bbR_+$ for $\phi\in\mathcal J^1$ and $w(X,t)>0$, the following inequality holds at the contact point:
\begin{align*}
    \phi_t+H_i(\phi_{x'},\phi_{x_i})\le 0& \quad \text{if}\quad X \in J_i^*,\\
    \phi_t+F_A(\phi_{x'},\phi_{x_1},\phi_{x_2})\le0 & \quad \text{if}\quad X  \in\Gamma.
\end{align*}

\item We say $w$ is a flux-limited supersolution of \eqref{eq:f} and \eqref{eq:FL} if $w$ is nonnegative and lower semicontinuous on $J\times\bbR_+$ and, whenever $w-\phi$ attains a local minimum at $(X,t)\in J\times\bbR_+$ for $\phi\in\mathcal J^1$, the following inequality holds at the contact point:
\begin{align*}
    \phi_t+H_i(\phi_{x'},\phi_{x_i})\ge 0& \quad \text{if}\quad X \in J_i^*,\\
    \phi_t+F_A(\phi_{x'},\phi_{x_1},\phi_{x_2})\ge0 & \quad \text{if}\quad X  \in\Gamma.
\end{align*}
\end{enumerate}
\end{definition}

\begin{lemma}[The critical normal slope on each branch]\label{le:cs}
Let $i =1,2$, and $\phi\in\mathcal J^1$ be a test function.

\begin{enumerate}
    \item Let $\overline{w}$ be a lower semicontinuous supersolution of \eqref{eq:f}, and suppose that $\overline{w}-\phi$ attains a local minimum of zero at $(X_0,t_0) \in \Gamma\times\bbR_+$.  We consider
    \begin{align*}
    \overline{p}_i := \sup\{ p \in \bbR : \exists\ r > 0,\, &\phi(X, t) + px_i \leq \overline{w}(X, t)\\ &\text{ for } (X,t) \in B_r(X_0,t_0) \cap (J_i\times\bbR_+) \}.
    \end{align*}
    If $\overline{p}_i < +\infty$, then we have
    $$
    \phi_t + H_i(\phi_{x'}, \phi_{x_i} + \overline{p}_i) \geq 0 \quad \text{at } (X_0,t_0) \text{ with } \overline{p}_i \geq 0.
    $$

    \item Let $\underline{w}$ be an upper semicontinuous subsolution of \eqref{eq:f}, and suppose that $\underline{w}-\phi$ attains a local maximum of zero at $(X_0, t_0) \in \Gamma\times\bbR_+$, where $\underline{w}(X_0,t_0)>0$. We consider
    \begin{align*}
    \underline{p}_i = \inf\{ p \in \mathbb{R} : \exists\ r > 0,\, &\phi(X,t) + px_i \geq \underline{w}(X,t)\\
     &\text{ for } (X,t) \in B_r(X_0,t_0) \cap (J_i\times\bbR_+) \}.
    \end{align*}
    If $\underline{w}$ satisfies
    \begin{equation}\label{eq:trace}
    \underline{w}(X_0,t_0) = \limsup_{\substack{(X,t)\to (X_0, t_0)\\ X \in J_i^*}} \underline{w}(X,t),
    \end{equation}
    then $\underline{p}_i>-\infty$ and
    \[
    \phi_t + H_i(\phi_{x'}, \phi_{x_i} + \underline{p}_i) \leq 0 \quad \text{at } (X_0,t_0) \text{ with } \underline{p}_i \leq 0.
    \]
\end{enumerate}
\end{lemma}

\begin{proof}
Part (1) follows from the first-order critical slope lemma
\cite[Lemma A.9]{Imbert2017b}. See also \cite[Lemma 3.4]{Imbert2017c}
for the degenerate parabolic version.

For (2), we must show that $\underline p_i$ is finite and that
\[
\phi_t+H_i(\phi_{x'},\phi_{x_i}+\underline p_i)\le0
\quad\text{at }(X_0,t_0).
\]
We adapt the argument of \cite[Lemma~A.10 and Remark~A.11]{Imbert2017b}
to branch $i$. See also \cite[Lemma~3.5]{Imbert2017c} for the parabolic case.
The obstacle prevents a direct application of the critical slope lemma.
Indeed, upper semicontinuity and $\underline w(X_0,t_0)>0$ do not guarantee
positivity nearby. At a zero of $\underline w$, an upper test $\psi$
need not satisfy $\psi_t+H_i(D\psi)\le0$.
To obtain a local subsolution of the branch equation without the obstacle,
choose $0<c<\underline w(X_0,t_0)$ and set
\[
b(t)=c-(t-t_0),\qquad \widetilde w(X,t)=\max\{\underline w(X,t),b(t)\}.
\]
Choose $0<r<\min\{c,t_0\}$ so that $b>0$ on $B_r(X_0,t_0)$. There $\widetilde w$ is an upper semicontinuous subsolution of the branch equation without the obstacle. Indeed, if $\widetilde w-\psi$ attains a local maximum in $J_i^*$ where $\widetilde w=\underline w$, then $\underline w-\psi$ also attains a local maximum there and $\underline w\ge b>0$. The obstacle subsolution inequality thus gives $\psi_t+H_i(D\psi)\le0$. Where $\widetilde w=b$, the same inequality follows from $b_t+H_i(0)=-1+1=0$.

Since $\widetilde w=\underline w$ at $(X_0,t_0)$, the trace condition
\eqref{eq:trace} and upper semicontinuity give
\begin{align*}
\underline w(X_0,t_0)
&=\limsup_{\substack{(X,t)\to(X_0,t_0)\\ X\in J_i^*}}\underline w(X,t)\\
&\le\limsup_{\substack{(X,t)\to(X_0,t_0)\\ X\in J_i^*}}\widetilde w(X,t)
\le\widetilde w(X_0,t_0)=\underline w(X_0,t_0).
\end{align*}

For each fixed $p\in\mathbb R$, since $b(t_0)=c<\underline w(X_0,t_0)=\phi(X_0,t_0)$,
continuity gives a radius $r_p\in(0,r)$ such that
\[
b(t)<\phi(X,t)+p x_i
\quad\text{for all }(X,t)\in B_{r_p}(X_0,t_0)\cap\bigl(J_i\times\bbR_+\bigr).
\]
Thus $\phi+p x_i\ge\widetilde w$ locally if and only if $\phi+p x_i\ge\underline w$ locally. In particular, $\widetilde w-\phi$ attains a local maximum of zero at $(X_0,t_0)$, and its critical slope is the same $\underline p_i$. Applying the first-order result to $\widetilde w$ proves (2).
\end{proof}

To establish the flux-limited subsolution property, we first show that every viscosity subsolution of \eqref{eq:HJs} satisfies the branchwise trace condition \eqref{eq:trace} at positive road contacts.

\begin{lemma}\label{le:branch-trace}
Let $v$ be a viscosity subsolution of \eqref{eq:HJs}. If $v-\phi$ attains
a local maximum at $(X_0,t_0)$ with $X_0=(x_0,0)$ for some $\phi\in\mathcal C^1$, with
$t_0>0$ and $v(X_0,t_0)>0$, then
\[
\limsup_{\substack{(X,t)\to(X_0,t_0)\\ y>0}}v(X,t)
=
\limsup_{\substack{(X,t)\to(X_0,t_0)\\ y<0}}v(X,t)=v(X_0,t_0).
\]
\end{lemma}

\begin{proof}
Without loss of generality, we may assume that $\phi(X_0,t_0)=v(X_0,t_0)$. Since $v$ is upper semicontinuous, the one-sided upper limits are bounded above by $v(X_0,t_0)$, i.e.,
\[
\limsup_{\substack{(X,t)\to(X_0,t_0)\\ \sigma y>0}}v(X,t)\le v(X_0,t_0)\ \text{for } \sigma=\pm1.
\]
Assume on the contrary that
\[
\limsup_{\substack{(X,t)\to(X_0,t_0)\\ y>0}}v(X,t)< v(X_0,t_0).
\]
By the strict limsup inequality above and the continuity of $\phi$, there exist $\delta>0$ and a neighborhood $U$ of $(X_0,t_0)$ such that
\[
\phi(X,t)-v(X,t)\ge \delta>0,\quad \forall\ (X,t)\in  U\cap \{y>0\}.
\]
For $M>0$, set
\[
\psi_M(X,t)=
\begin{cases}
\phi(X,t)-2My,& y\ge0,\\
\phi(X,t)-My,& y<0.
\end{cases}
\]
For each fixed $M>0$, shrink $U$ so that $2M|y|<\delta$ throughout $U$.
Then $\psi_M>v$ on $U\cap\{y>0\}$, while $\psi_M\ge\phi\ge v$ on $U\cap\{y\le0\}$.
Hence $\psi_M\in\mathcal C^1$ and $v-\psi_M$ attains a local maximum of zero at $(X_0,t_0)$.

Write $-\lambda=\phi_t(X_0,t_0)$, $p'=\phi_x(X_0,t_0)$, $p_1=\phi_y(x_0,0+,t_0)$ and
$p_2=-\phi_y(x_0,0-,t_0)$. Then, the two normal slopes of $\psi_M$ at $(X_0,t_0)$ are $p_1-2M$ and $p_2+M$. Since $v(X_0,t_0)>0$, the weak
interface inequality gives
\[
\min\bigl\{H_1(p',p_1-2M)-\lambda,\ H_2(p',p_2+M)-\lambda,\
           L(p',p_1,p_2)+M\bigr\}\le0.
\]
All three terms tend to $+\infty$ as $M\to\infty$, a contradiction.

If the strict gap occurs on $y<0$, interchanging the two branches gives the same contradiction.
\end{proof}

The following theorem relates viscosity and flux-limited subsolutions and supersolutions.

\begin{theorem}\label{th:viscosity-to-flux-limited}
    For any function $v:\mathbb{R}^2\times\bbR_+\to \mathbb{R}$, we define a function $w:J\times\bbR_+\to \mathbb{R}$ by
    \begin{equation}\label{eq:trans}
        w(x',x_i,t)=\begin{cases}
        v(x',x_i,t), & i=1,\\
        v(x',-x_i,t), &i=2.
    \end{cases}
    \end{equation}
    If $v$ is a viscosity subsolution (respectively, supersolution) of \eqref{eq:HJs}, then $w$ is a flux-limited subsolution (respectively, supersolution) of \eqref{eq:f} and \eqref{eq:FL}. When initial values are prescribed, the same change of coordinates applies at $t=0$.
\end{theorem}

\begin{proof}
    The change of coordinates \eqref{eq:trans} preserves the field equation on each open branch. It remains to verify the inequalities on the road.

    \smallskip\noindent\textbf{Step 1. Subsolutions: bound the two branch terms.}
    Let $v$ be a subsolution and suppose that $v-\phi$ attains a local
    maximum of zero at $(X_0,t_0)$ with $X_0=(x_0,0)$ and $v(X_0,t_0)>0$, after adding
    a constant to $\phi$ if necessary. Write
    $$
    -\lambda=\phi_t(X_0,t_0),\ p'=\phi_x(X_0,t_0),\ p_1=\phi_y(x_0,0+,t_0),\ p_2=-\phi_y(x_0,0-,t_0).
    $$
    We must show that $F_A(p',p_1,p_2)\le\lambda$.
    Lemma~\ref{le:branch-trace} gives \eqref{eq:trace} at this point.
    Under \eqref{eq:trans}, the two one-sided limits are precisely the
    branchwise limits in Lemma~\ref{le:cs}(2).
    Lemma \ref{le:cs}(2) gives, for each $i$, a critical normal slope
    $-\infty<\underline{p}_i\le0$ such that
    $$
    -\lambda+(p')^2+(p_i+\underline{p}_i)^2+1\le 0.
    $$
    If $p_i\ge0$, then $\min\{p_i,0\}=0$. If $p_i<0$, then
    $p_i+\underline p_i\le p_i<0$. In both cases,
    \[
    (p')^2+\bigl(\min\{p_i,0\}\bigr)^2+1
    \le (p')^2+(p_i+\underline p_i)^2+1
    \le\lambda,\qquad i=1,2.
    \]
    
    \smallskip\noindent\textbf{Step 2. Subsolutions: bound the flux limiter.}
    The explicit formula
    \[
    F_A(p',p_1,p_2)=1 + (p')^2 +
    \max\bigl\{a^2(p')^4,\;(\min\{p_1,0\})^2,\;(\min\{p_2,0\})^2\bigr\}
    \]
    and the bounds from Step 1 leave only $(p')^2+1+a^2(p')^4\le\lambda$ to prove.
    This follows from the critical slope estimate whenever
    $a^2(p')^4\le\max_{i=1,2}(p_i+\underline p_i)^2$.
    It remains to consider the case
    \[
    a(p')^2>\max_{i=1,2}|p_i+\underline p_i|.
    \]

    Write $\phi$ in the
    branch coordinates of \eqref{eq:trans}. For every sufficiently small
    $\e>0$, choose $\delta>0$ so that
    \[
    p_i+\underline p_i+\delta<a(p')^2-\e,\qquad i=1,2.
    \]
    By the definition of $\underline p_i$ and since $x_i\ge0$, for each
    $i=1,2$ there exists $r_i>0$ such that
    \[
    w(x',x_i,t)\le \phi(x',x_i,t)+(\underline p_i+\delta)x_i
    \quad\text{on }B_{r_i}(X_0,t_0)\cap(J_i\times\bbR_+).
    \]
    Since $\phi \in C^1$ in each branch, we have
    \[
    \phi(x',x_i,t)-\phi(x',0,t)=(p_i+o(1))x_i
    \quad\text{as }(x',x_i,t)\to(X_0,t_0).
    \]
    Shrinking the neighborhoods on both branches, the strict slope
    inequalities therefore give
    \[
    w(x',x_i,t)\le \phi(x',0,t)+(a(p')^2-\e)x_i,\qquad i=1,2.
    \]
    In the original coordinates, the right hand side of the inequality is the test function
    $\psi(X,t)=\phi(x,0,t)+(a(p')^2-\e)|y|$.
    At the contact point,
    \[
    \psi(X_0,t_0)=\phi(X_0,t_0)=v(X_0,t_0).
    \]
    Thus $v-\psi$ attains a local maximum of zero at $(X_0,t_0)$.
    Both normal slopes measured away from the road equal $a(p')^2-\e$.
    Since $v(X_0,t_0)>0$, the weak interface inequality gives
    \[
    \min\bigl\{-\lambda+(p')^2+(a(p')^2-\e)^2+1,\;2\e\bigr\}\le0.
    \]
    As $2\e>0$, the first term is nonpositive. Letting $\e\to 0$ yields $(p')^2+a^2(p')^4+1\le\lambda$, completing the subsolution proof.

    \smallskip\noindent\textbf{Step 3. Supersolutions: choose a common normal slope.}
    Let $v$ be a supersolution and suppose that $v-\phi$ attains a local minimum of zero at $(X_0,t_0)$. Use the same notation for the derivatives of $\phi$ at this point.
    
    We need to show that 
    $$
    F_A(p',p_1,p_2)\ge\lambda.
    $$
    Suppose, for contradiction, that $F_A(p',p_1,p_2)<\lambda$. The explicit formula for $F_A$ gives
    \[
    \max\bigl\{a^2(p')^4,\;(\min\{p_1,0\})^2,\;(\min\{p_2,0\})^2\bigr\}
    <\lambda-(p')^2-1.
    \]
    Hence $p_i>-\sqrt{\lambda-(p')^2-1}$ for $i=1,2$, and we may choose $s$ such that
    \begin{equation}\label{eq:supersolution-slope}
    a(p')^2<s<\sqrt{\lambda-(p')^2-1}.
    \end{equation}

    Fix a branch $i$ and let $\overline p_i$ be the critical slope in
    Lemma~\ref{le:cs}(1). If $\overline p_i<+\infty$, that lemma gives
    \[
    (p_i+\overline p_i)^2\ge\lambda-(p')^2-1.
    \]
    Since $p_i+\overline p_i\ge p_i>-\sqrt{\lambda-(p')^2-1}$, this implies
    $p_i+\overline p_i\ge\sqrt{\lambda-(p')^2-1}>s$. Hence $s-p_i<\overline p_i$.
    If $\overline p_i=+\infty$, the same strict inequality holds since
    $s-p_i$ is finite.

    \smallskip\noindent\textbf{Step 4. Supersolutions: verify the inequality at a local minimum.}
    By the definition of $\overline p_i$ and since $x_i\ge0$, we have
    \[
    \psi(x',x_i,t):=\phi(x',x_i,t)+(s-p_i)x_i\le w(x',x_i,t),
    \qquad i=1,2,
    \]
    near $(X_0,t_0)$ on each branch, with $\psi(X_0,t_0)=w(X_0,t_0)$.
    In the original coordinates, the test function is
    \[
    \psi(X,t)=
    \begin{cases}
        \phi(X,t)+(s-p_1)y, & y\ge0,\\
        \phi(X,t)-(s-p_2)y, & y<0.
    \end{cases}
    \]
    Both branches agree at $y=0$, so $\psi\in\mathcal C^1$ and
    $v-\psi$ attains a local minimum of zero at $(X_0,t_0)$.
    At this point,
    \[
    \psi_t(X_0,t_0)=-\lambda,\quad
    \psi_x(X_0,t_0)=p',\quad
    \psi_y(x_0,0+,t_0)=-\psi_y(x_0,0-,t_0)=s.
    \]
    Applying the weak supersolution inequality to this test in the
    original coordinates gives
    \[
    \max\bigl\{-\lambda+(p')^2+s^2+1,\;2a(p')^2-2s\bigr\}\ge0.
    \]
    By \eqref{eq:supersolution-slope}, both terms are negative, a contradiction.
\end{proof}

We are now ready to prove Proposition~\ref{pr:comp}.

\begin{proof}[Proof of Proposition \ref{pr:comp}]
Let $\underline v$ and $\overline v$ be the viscosity subsolutions and supersolutions in Proposition~\ref{pr:comp}. By Theorem~\ref{th:viscosity-to-flux-limited}, their transforms $\underline w$ and $\overline w$ under \eqref{eq:trans} are respectively a flux-limited subsolution and a flux-limited supersolution
of \eqref{eq:f} and \eqref{eq:FL}. Hence, it suffices to show $\underline w\le\overline w$. 

Fix $T>0$ and suppose, by contradiction, that
$$
\underline w(X,t)>\overline w(X,t)\ \text{at some } (X,t)\in J\times(0,T).
$$

\smallskip\noindent\textbf{Step 1. Locate a positive maximum at positive times.}
We follow \cite[proof of Theorem 1.3]{Imbert2017b}. Each $H_i$ is continuous,
convex and coercive, and the flux limiter $A_L$ is continuous and convex with
\[
A_L(p')=(p')^2+a^2(p')^4+1\ge (p')^2+1
=\max_{i=1,2}\min_{p_i\in\mathbb R}H_i(p',p_i).
\]
For $0<\gamma\le1$, let $G_\gamma$ denote the nonnegative vertex test function with compatibility parameter $\gamma$ from that proof. Let $d$ denote the junction distance and set
\[
\Psi(X,t;Y,\tau):= \underline w(X,t)-\overline w(Y,\tau)-z(X,Y,t,\tau),
\]
where
\[
z(X,Y,t,\tau)=\varepsilon G_\gamma(X/\varepsilon,Y/\varepsilon)
 +\frac{(t-\tau)^2}{2\nu}+\frac{\eta}{T-t}+\alpha d(0,X)^2.
\]
Maximize $\Psi$ over $X,Y\in J$, $0\le t<T$ and $0\le\tau\le T$.
Choose $\eta>0$ small enough that testing at the point of strict
inequality with $Y=X$ and $\tau=t$ gives a positive lower bound $m$
for the supremum when $\alpha,\varepsilon$ are small. Here we use
$G_\gamma(Z,Z)\le\gamma\le1$.
Since $\overline w\ge0$ and $\underline w$ is bounded above, the
superlinear growth of $G_\gamma$ and the localization terms ensure
attainment. At a maximum,
\[
d(X,Y)\le\omega(\varepsilon),\qquad
\alpha d(0,X)^2+\frac{(t-\tau)^2}{2\nu}+\frac{\eta}{T-t}\le C,
\]
where $\omega(\varepsilon)\to0$ as in \cite[proof of Theorem~1.3]{Imbert2017b}.
Fix $\varepsilon$ so that $\operatorname{Lip}(g_0)\omega(\varepsilon)<m$.
For fixed $\alpha,\gamma>0$, if either time were zero along a sequence
$\nu\downarrow0$, both would tend to zero. Passing to a subsequence
with $X\to X_0$ and $Y\to Y_0$, semicontinuity and the initial ordering
would give
\[
m\le g_0(X_0)-g_0(Y_0)\le\operatorname{Lip}(g_0)\omega(\varepsilon)<m.
\]
Thus both times are positive for small $\nu$, and the time penalties
also give $\tau<T$. Since $\underline w(X,t)\ge m>0$, the obstacle
is inactive at the subsolution test point.

\smallskip\noindent\textbf{Step 2. Compare the Hamiltonians at the two test points.}
At the maximum from Step 1, fix $(Y,\tau)$ and set
$\phi(X',t')=\overline w(Y,\tau)+z(X',Y,t',\tau)$.
Then $\underline w-\phi$ attains a local maximum at $(X,t)$.
Since $\underline w(X,t)>0$, the subsolution inequality gives
\[
\frac{t-\tau}{\nu}+\frac{\eta}{(T-t)^2}
+\sum_{i=1}^2 \dso_{J_i^*}(X) H_i(D_X z)
+\dso_{\Gamma}(X) F_A(D_X z)\le 0.
\]
Fixing $(X,t)$ instead, set
$\psi(Y',t')=\underline w(X,t)-z(X,Y',t,t')$.
Then $\overline w-\psi$ attains a local minimum at $(Y,\tau)$, and the supersolution inequality gives
\[
\frac{t-\tau}{\nu}
+\sum_{i=1}^2 \dso_{J_i^*}(Y) H_i(-D_Y z)
+\dso_{\Gamma}(Y) F_A(-D_Y z)\ge 0.
\]
All derivatives of $z$ are evaluated at $(X,Y,t,\tau)$. 
On $\Gamma$, the argument of $F_A$ consists of the tangential derivative
and the two normal derivatives measured away from the road. Subtracting
the inequalities cancels $(t-\tau)/\nu$. For fixed $\varepsilon$, the
scaled distance is bounded by $\omega(\varepsilon)/\varepsilon$.
The gradient bounds and compatibility estimate of
\cite[Theorem~1.1, (1.11)--(1.12)]{Imbert2017b} therefore give
\[
\frac{\eta}{T^2}\le C_\varepsilon\sqrt{\alpha}
                     +\omega_\varepsilon(\gamma),
\qquad \lim_{\gamma\downarrow0}\omega_\varepsilon(\gamma)=0.
\]
Indeed, the localization term changes the first gradient by at most
$2\alpha d(0,X)\le2\sqrt{C\alpha}$, and $H_i$ and $F_A$ are Lipschitz
on bounded sets. Letting $\alpha\to0$ and then $\gamma\to0$ yields
$\eta/T^2\le0$.

This contradicts $\eta>0$. Thus $\underline w\le\overline w$ on $J\times[0,T)$
for every $T>0$. Returning to the original coordinates gives
$\underline v\le\overline v$ on $\bbR^2\times\overline{\bbR_+}$.
\end{proof}

We now extend Proposition~\ref{pr:comp} to subsolutions that are unbounded above
by adapting the truncation argument of Henderson and Lam
\cite[Theorem~A.1]{Henderson2026}.

\begin{lemma}\label{le:phase-truncation}
Let $u$ be a finite upper semicontinuous viscosity subsolution of the Hamilton--Jacobi obstacle problem \eqref{eq:HJs} on $\mathbb R^2\times(0,T)$ in the sense of Definition~\ref{def:phase-viscosity}(1). For $K>T$, the function
\[
u_K(X,t)=\min\{u(X,t)+t,K\}-t
\]
is also a viscosity subsolution of \eqref{eq:HJs} in the same sense and is bounded above by $K$. If $u$ is upper semicontinuous up to $t=0$ and $u(\cdot,0)\le g_0$, then for every $X\in\mathbb R^2$,
\[
\limsup_{\substack{(Y,\tau)\to(X,0)\\ \tau>0}}u_K(Y,\tau)
\le u_K(X,0)\le g_0(X).
\]
\end{lemma}

\begin{proof}
For $\delta>0$, define the smooth truncation function $\zeta$ by
\[
\zeta(s)=K-\delta\log(1+\exp((K-s)/\delta)),
\]
and let $w=\zeta(u+t)-t$. Then $0<\zeta'<1$ and
$0\le\min\{s,K\}-\zeta(s)\le\delta\log 2$ for every $s\in\mathbb R$.

\smallskip\noindent\textbf{Step 1. $w$ is a viscosity subsolution.} Suppose that $w-\phi$ attains a local maximum at $(X_0,t_0)$ with $w(X_0,t_0)>0$. We may assume that $(w-\phi)(X_0,t_0)=0$. Then
\[
\phi(X_0,t_0)+t_0=w(X_0,t_0)+t_0=\zeta(u(X_0,t_0)+t_0)<K.
\]
By continuity of $\phi+t$, there is a neighborhood $U$ of $(X_0,t_0)$ such that
\[
\phi+t<K,\qquad w-\phi\le 0\quad\text{in }U.
\]
Let $\psi=\zeta^{-1}(\phi+t)-t$ in $U$. This is an admissible local test function. Since $\zeta$ is increasing,
\[
\begin{cases}
u-\psi=\zeta^{-1}(w+t)-\zeta^{-1}(\phi+t)\le 0 \quad \text{in }U,\\
(u-\psi)(X_0,t_0)=0,\quad u(X_0,t_0)\ge w(X_0,t_0)>0.
\end{cases}
\]
Thus $u-\psi$ attains a local maximum at $(X_0,t_0)$ with $u(X_0,t_0)>0$.

Set $\theta=\zeta'(u(X_0,t_0)+t_0)\in(0,1)$. Differentiating $\phi+t=\zeta(\psi+t)$
in time gives 
$$
\phi_t=\theta\psi_t-(1-\theta).
$$
If $X_0$ lies in the field, then $\nabla\phi=\theta\nabla\psi$.
By convexity of $H$, $H(0)=1$, and the field subsolution inequality for $u$,
\[
\phi_t+H(\nabla\phi)
\le\theta\psi_t-(1-\theta)+\theta H(\nabla\psi)+(1-\theta)H(0)
=\theta\bigl(\psi_t+H(\nabla\psi)\bigr)\le0.
\]
If $X_0=(x_0,0)$, differentiating on each side of the road gives
$\nabla^\pm\phi=\theta\nabla^\pm\psi$. Hence
\[
\phi_t+H(\nabla^\pm\phi)\le\theta\bigl(\psi_t+H(\nabla^\pm\psi)\bigr),
\]
and $\db{\phi_y}=\theta\db{\psi_y}$. Therefore
\[
B[\phi]=\theta B[\psi]-2a\theta(1-\theta)\psi_x^2\le\theta B[\psi],
\]
which, together with the field estimates on the two sides, gives
\begin{align*}
&\min\{\phi_t+H(\nabla^+\phi),\,\phi_t+H(\nabla^-\phi),\,B[\phi]\}\\
&\qquad\le\theta\min\{\psi_t+H(\nabla^+\psi),\,\psi_t+H(\nabla^-\psi),\,B[\psi]\}\le0.
\end{align*}
Thus $w$ is a viscosity subsolution in the sense of
Definition~\ref{def:phase-viscosity}(1).

\smallskip\noindent\textbf{Step 2. $u_K$ is a viscosity subsolution.}
Since $0\le u_K-w\le\delta\log 2$, $w$ converges to $u_K$ uniformly as $\delta\to 0$. The field inequality passes to the limit by viscosity stability. At a road point, a subsequence of approximating maxima gives either the road inequality itself or one of the one-sided field inequalities, each of which implies the required minimum is nonpositive. 

Finally, under the additional initial trace assumptions, for every $X\in\mathbb R^2$,
\[
\limsup_{\substack{(Y,\tau)\to(X,0)\\\tau>0}}u_K(Y,\tau)
\le\min\{u(X,0),K\}=u_K(X,0)\le g_0(X).
\]
\end{proof}

For the common bounded Lipschitz datum in Proposition~\ref{pr:comp}, its comparison proof on $(0,T)$ now applies to $u_K$ and the original supersolution. Letting $K\to\infty$ gives the ordering for $u$ on each finite time interval.

\begin{proof}[Proof of Lemma~\ref{le:singular-shift}]
Following \cite[proof of Corollary A.2]{Henderson2026}, fix $\tau,T,\eta>0$ and $K>T$. Let
$$
\underline u_K(X,t)=\min\{\underline u(X,t+\tau)-\eta,K-t\}.
$$
Note that $\underline u(X,t+\tau)-\eta$ is a viscosity subsolution of \eqref{eq:HJs} on $\mathbb R^2\times(0,T)$ and is upper
semicontinuous up to $t=0$. By Lemma~\ref{le:phase-truncation}, $\underline u_K$ is also a viscosity subsolution, bounded above by $K$ and upper semicontinuous up to $t=0$.

Since $\underline u(0,\tau)=0$, and $\underline u$ is upper semicontinuous, there exists $r>0$ such that 
$$
\underline u(X,\tau)\le\eta,\quad \forall\ |X|\le r.
$$ 
Define the bounded Lipschitz datum
\[
g(X)=K\min\{|X|/r,1\}.
\]
We have $\underline u_K(X,0)\le0\le g(X)$ on $|X|\le r$, and elsewhere $\underline u_K(X,0)\le K=g(X)$.

Extend $\bar u$ to $t=0$ by $\bar u(X,0)=g(X)$. Then we have
$$
\bar u(X,0)\le \liminf_{\substack{(Y,\tau)\to(X,0)\\\tau>0}}\bar u(Y,\tau),\quad \forall\ X\in\mathbb R^2.
$$
Hence, $\bar u$ is lower semicontinuous on $\mathbb R^2\times[0,\infty)$ and is a viscosity supersolution of \eqref{eq:HJs} on $\mathbb R^2\times(0,\infty)$ with the initial condition $\bar u(X,0)=g(X)$.

By the finite-time comparison proved above for Proposition~\ref{pr:comp}, we have $\underline u_K\le \bar u$ on $0<t<T$. Letting $K\to\infty$ and then $\eta\to 0$ proves the claim, since $T$ was arbitrary.
\end{proof}

\section{Parabolic and phase estimates}\label{sec:A}
\subsection{Estimates for the density \texorpdfstring{$u$}{u}}
We begin with the parabolic comparison principle for the Wentzell boundary condition.

\begin{proposition}[Comparison principle\ {\cite[Proposition 4.2]{Li2017}}]\label{pr:parabolic-comparison}
Suppose that $\bar u$ is bounded below and $\underline u$ is bounded above, and that they satisfy
\begin{equation}\label{eq:ups}
\begin{cases}
\bar u_t-\Delta \bar u\ge \bar u(1-\bar u), &y\ne0,\quad t>0,\\
\db{\bar u}=0,\ \ \db{{\bar u}_y}\le-2a\bar u_{xx},&y=0,\quad t>0,
\end{cases}
\end{equation}
\begin{equation}\label{eq:los}
\begin{cases}
\underline u_t-\Delta \underline u\le \underline u(1-\underline u), &y\ne0,\quad t>0,\\
\db{\underline u}=0,\ \ \db{{\underline u}_y}\ge-2a\underline u_{xx},&y=0,\quad t>0,
\end{cases}
\end{equation}
respectively. Moreover, suppose $\bar u$, $\underline u \in C^{2,1}\left(\overline{\bH_+}\times(0,T]\right)\cap C^{2,1}\left(\overline{\bH_-}\times(0,T]\right)\cap C\left(\overline{\bbR^2}\times(0,T]\right)$ for every $T>0$, and $\bar u|_{t=0}\ge \underline u |_{t=0}$ a.e. in $\bbR^2$ and the initial condition is satisfied in the $L^2$-sense. Then either $\bar u > \underline u$ for all $t > 0$, or there exists $\tau>0$ such that $\bar u\equiv\underline u$ for $0<t\le\tau$.
\end{proposition}

We first establish upper and lower bounds for the solution of \eqref{eq:EBC}.

\begin{lemma}\label{le:bu}
Let $u$ be the solution of \eqref{eq:EBC}. Then
\begin{equation}\label{eq:ubu}
   \limsup_{t\to\infty}\sup_{X\in\bbR^2}u(X,t)\le1.
\end{equation}
Moreover, there exists $\sigma>0$ such that
\begin{equation}\label{eq:lbu}
\liminf_{t\to\infty} \inf_{|X|\le t/2}u(X,t)\ge \sigma.
\end{equation}
\end{lemma}

\begin{proof}
\noindent\textbf{Step 1. Upper bound of $u$.}
Our goal is to prove \eqref{eq:ubu}. The function
$1+\Vert u_0\Vert_{\infty}\mathrm{e}^{-t}$ is a supersolution of
\eqref{eq:EBC}; comparison therefore gives \eqref{eq:ubu}.

For the lower bound, following the strategy of
\cite[Section 7.2.2]{Henderson2026}, we first prove a lower bound away from
the road and then extend it to a neighborhood of the road.

\medskip
\noindent\textbf{Step 2. Lower bound away from the road.}
Our goal is to find $h,\eta>0$ such that
\[
u(X,t)\ge\eta
\quad\text{for }t\ge4,\quad |X|\le\frac{3t}{4},\quad |y|\ge h.
\]

Let $\lambda_R$ and $\phi_R$ be the principal Dirichlet eigenvalue and
positive eigenfunction of $-\Delta$ in $B_R(0)$, normalized by
$\sup\phi_R=\phi_R(0)=1$. Choose $R$ such that $\lambda_R=1/3$, and set
$h=R+1$. For $0\le c\le1$ and $\be=(e_1,e_2)\in\bbS^1$, define
\[
\psi_{c,\be}(X)=e^{-\frac{c}{2}\be\cdot X}\phi_R(X)
\quad\text{for }X\in B_R(0).
\]
Then $\psi_{c,\be}$ is the positive Dirichlet eigenfunction of the
drift operator:
\[
\begin{cases}
-\Delta\psi_{c,\be}-c\be\cdot\nabla\psi_{c,\be}
=\left(\lambda_R+\dfrac{c^2}{4}\right)\psi_{c,\be}
&\text{in }B_R(0),\\
\psi_{c,\be}=0&\text{on }\partial B_R(0).
\end{cases}
\]
Moreover, $\psi_{c,\be}(0)=1$ and
$0\le\psi_{c,\be}\le e^{R/2}$ uniformly in $c$ and $\be$.

We first consider the region above the road. For $e_2\ge0$, let
\[
\mathcal B_{c,\be}(\tau)=B_R\bigl(c\tau e_1,h+c\tau e_2\bigr)
\]
and define
\[
\underline w_{\eta,c,\be}(X,\tau)=
\begin{cases}
\eta\psi_{c,\be}\bigl(x-c\tau e_1,y-h-c\tau e_2\bigr),
&X\in\mathcal B_{c,\be}(\tau),\\
0,&\text{otherwise}.
\end{cases}
\]
Since $e_2\ge0$, the moving ball remains strictly above the road. In
$\mathcal B_{c,\be}(\tau)$, the eigenvalue equation gives
\[
(\partial_\tau-\Delta)\underline w_{\eta,c,\be}
=\left(\lambda_R+\frac{c^2}{4}\right)
\underline w_{\eta,c,\be}.
\]
If $0<\eta e^{R/2}\le 1/3$, then
$\lambda_R + c^2/4 < 2/3 \le 1-\underline w_{\eta,c,\be}$.
Consequently,
\[
(\partial_\tau-\Delta)\underline w_{\eta,c,\be}
\le\underline w_{\eta,c,\be}
\bigl(1-\underline w_{\eta,c,\be}\bigr).
\]

By the continuity and positivity of $u(\cdot,1)$, we can choose $\eta>0$
independently of $c$ and $\be$, with $\eta e^{R/2}\le1/3$, so that
\[
\underline w_{\eta,c,\be}(X,0)\le u(X,1).
\]
On the lateral boundary of the moving ball,
$\underline w_{\eta,c,\be}=0\le u(\cdot,\tau+1)$. The parabolic comparison
principle on the moving ball therefore gives
\[
\underline w_{\eta,c,\be}(X,\tau)\le u(X,\tau+1)
\quad\text{for }X\in\mathcal B_{c,\be}(\tau).
\]
For $t\ge4$, $|X|\le3t/4$, and $y\ge h$, choose $c\in[0,1]$ and
$\be=(e_1,e_2)\in\bbS^1$ with $e_2\ge0$ such that
\[
(ce_1,ce_2)=\left(\frac{x}{t-1},\frac{y-h}{t-1}\right).
\]
Such a choice is possible since $|(x,y-h)|\le |X|\le3t/4\le t-1$.
Since $X=(c(t-1)e_1,h+c(t-1)e_2)$ is the center of
$\mathcal B_{c,\be}(t-1)$, the comparison inequality at $\tau=t-1$ gives
\[
u(X,t)\ge\underline w_{\eta,c,\be}(X,t-1)
=\eta\psi_{c,\be}(0)=\eta.
\]

Repeating the argument below the road and taking the smaller of the
two constants gives
\begin{equation}\label{eq:field-lower}
u(X,t)\ge\eta
\quad\text{for }t\ge4,\quad |X|\le\frac{3t}{4},\quad |y|\ge h.
\end{equation}

\medskip
\noindent\textbf{Step 3. Lower bound near the road.}
Our goal is to find $\zeta>0$ such that, for all sufficiently large $t$,
\[
u(X,t)\ge\zeta
\quad\text{for }|x|\le t/2,\quad |y|\le h.
\]

Let $\eta$ and $h$ be as in Step 2. Choose a nonzero, smooth, nonnegative function $\varphi\le\eta$ supported in a
compact ball contained in $\{y>h\}$, and choose $M>0$ such that
$\operatorname{supp}\varphi\subset B_M(0)$. Let $w_\varphi$ be the solution of
\eqref{eq:EBC} with initial data $\varphi$. By comparison with zero and the
strong comparison principle, $w_\varphi>0$ for $t>0$. Since $w_\varphi$ is also
continuous, we have
\[
\zeta:=\min_{|y|\le h}w_\varphi(0,y,1)>0.
\]

Fix $t\ge\max\{5,4M+3\}$ and $|x_0|\le t/2$. For every
$X\in\operatorname{supp}\varphi$, we have $y>h$ and
\[
|(x+x_0,y)|\le |x_0|+|X|
\le\frac{t}{2}+M\le\frac{3(t-1)}{4}.
\]
Thus \eqref{eq:field-lower}, applied at time $t-1$, yields
\[
u(x+x_0,y,t-1)\ge\eta\ge\varphi(X)
\quad\text{on }\operatorname{supp}\varphi.
\]
Outside the support of $\varphi$, we have $u(x+x_0,y,t-1)\ge0=\varphi(X)$.
Consequently,
\begin{equation}\label{eq:road-lower-initial}
u(x+x_0,y,t-1)\ge\varphi(X)\quad\text{for }X\in\bbR^2.
\end{equation}

Define $\widetilde u(X,\tau)=u(x+x_0,y,t-1+\tau)$ for $0\le \tau\le1$.
Since the translation is horizontal, the road remains at $y=0$, and
$\widetilde u$ satisfies
\[
\begin{cases}
\widetilde u_\tau-\Delta\widetilde u=\widetilde u(1-\widetilde u),
&y\ne0,\quad 0<\tau\le1,\\
\db{\widetilde u}=0,\qquad
\db{\widetilde u_y}=-2a\widetilde u_{xx},
&y=0,\quad 0<\tau\le1.
\end{cases}
\]
The function $w_\varphi$ solves the same problem with initial datum $\varphi$.
By \eqref{eq:road-lower-initial} and comparison,
\[
w_\varphi(X,\tau)\le\widetilde u(X,\tau)
\quad\text{for }X\in\bbR^2,\quad 0\le \tau\le1.
\]
In particular, at $\tau=1$ and $x=0$,
\[
u(x_0,y,t)\ge w_\varphi(0,y,1)\ge\zeta
\quad\text{for }|x_0|\le t/2,\quad |y|\le h.
\]
The function $w_\varphi$ is fixed independently of $x_0$ and $t$, so the same
constant $\zeta$ applies throughout this region.

\medskip
\noindent\textbf{Step 4. Combining the estimates.}
The two cases $|y|\ge h$ and $|y|\le h$ cover the ball
$|X|\le t/2$. Therefore, \eqref{eq:field-lower} and Step 3 prove
\eqref{eq:lbu} with $\sigma=\min\{\eta,\zeta\}$.
\end{proof}

\begin{lemma}[Exponential upper bound]\label{le:exponential-upper}
For every $L\ge 1/a$, set $Q_L=1+L^2+a^2L^4$. There exists $C_L>0$ such that
\[
u(X,t)\le C_L
\exp\bigl(-L|x|-aL^2|y|+Q_Lt\bigr)
\quad\text{for }(X,t)\in\bbR^2\times\overline{\bbR_+}.
\]
\end{lemma}

\begin{proof}
Define
\[
W(X,t)=C_L e^{-L|x|-aL^2|y|+Q_Lt}.
\]
Choose $R_0$ so that $\operatorname{supp}u_0\subset B_{R_0}(0)$.
Taking $C_L=\|u_0\|_\infty e^{(L+aL^2)R_0}$ gives
$W(\cdot,0)\ge u_0$. To apply the classical comparison principle, write
\[
W=\min\{W_+,W_-\},\qquad
W_\pm(X,t)=C_L e^{\pm Lx-aL^2|y|+Q_Lt}.
\]
For either sign, the choice of $Q_L$ gives
\[
(W_\pm)_t-\Delta W_\pm-W_\pm(1-W_\pm)=W_\pm^2\ge0,\quad y\ne0.
\]
On the road, $W_\pm$ is continuous and
\[
\db{(W_\pm)_y}+2a(W_\pm)_{xx}=-2aL^2W_\pm+2aL^2W_\pm=0.
\]
Since $u$ is bounded above, $W_\pm\ge0$, and $u_0\le W(\cdot,0)\le W_\pm(\cdot,0)$,
Proposition~\ref{pr:parabolic-comparison} gives $u\le W_\pm$ on
$\bbR^2\times[0,\infty)$ for both signs, as in
\cite[proof of Theorem~5.2]{Li2017}. Hence $u\le\min\{W_+,W_-\}=W$.
\end{proof}

\subsection{Estimates for the rescaled density \texorpdfstring{$u^\e$}{u-epsilon}}
\begin{lemma}\label{le:eou}
There exists a constant $C$, independent of $\e>0$, such that
\[
0<u^\e\le C,\quad \forall\ (X,t)\in \bbR^2\times\bbR_+.
\]
Moreover, for every compact $K\subset\bbR^2\times\bbR_+$,
\[
\limsup_{\e\to0}\sup_K u^\e\le 1.
\]
There exists $\sigma\in(0,1)$ such that, for every $\delta_*>0$,
there is $\e_0>0$ with
\[
u^\e(X,t)>\sigma,\qquad t\ge\delta_*,\quad |X|\le t/2,\quad 0<\e\le\e_0.
\]
\end{lemma}

\begin{proof}
The first two assertions follow from the positivity of $u$ and the upper
bound in the proof of Lemma~\ref{le:bu}. By \eqref{eq:lbu}, choose
$\sigma\in(0,1)$ and $T_0>0$ so that $u(X,T)>\sigma$ for
$T\ge T_0$ and $|X|\le T/2$. Take $\e_0=\delta_*/T_0$ and apply
this estimate at $(X/\e,t/\e)$, since $t/\e\ge T_0$.
\end{proof}

\begin{lemma}[Far-field decay]\label{le:far-field}
There exists $R>0$ such that
\[
\lim_{\e\to0}\sup_{|X|\ge R}u^\e(X,1)=0.
\]
\end{lemma}

\begin{proof}
Fix $L\ge 1/a$. Evaluating Lemma~\ref{le:exponential-upper} at
$(X/\e,1/\e)$ and using $aL^2\ge L$ and $|x|+|y|\ge|X|$ gives
\[
u^\e(X,1)\le C_L
\exp\left(\frac{-L|X|+Q_L}{\e}\right).
\]
Choose $R>Q_L/L$. The right-hand side then tends to zero uniformly
for $|X|\ge R$.
\end{proof}

\subsection{Proof of Lemma~\ref{le:vbdd}}\label{sec:phase-estimate-proof}
\begin{proof}
With $M=\max\{1,C,\|u_0\|_\infty\}$, Lemma~\ref{le:eou} gives
$u^\e\le M$ for $t\ge0$ and $u^\e(X,\delta)>\sigma$ for
$|X|\le\delta/2$ and all sufficiently small $\e$.
Taking logarithms proves \eqref{eq:phase-lower} and \eqref{eq:phase-cone}
with $\lambda=1/2$.

For the local bound in part~(1), we need to prove that, for any sufficiently small $\delta>0$, there exists $C=C(\delta)$ such that
\begin{equation}\label{eq:ubv}
v^\e(X,t)\le C(\delta)\quad \text{on} [-1/\delta,1/\delta]^2\times[2\delta,1/\delta].
\end{equation}

Set $r=\delta/4$. We prove \eqref{eq:ubv} first on $|X|\le r$ and
then on $|X|\ge r$, using the first estimate on the common boundary $|X|=r$.

\smallskip\noindent\textbf{Case 1. The inner region $|X|\le r$.}
By Lemma~\ref{le:eou},
for all sufficiently small $\e$,
\[
 u^\e(X,t)\ge\sigma\quad \forall\ t\ge\delta,\ |X|\le r.
\]
Indeed, $t/\e$ is sufficiently large and $|X|/\e\le t/(2\e)$.
Hence $v^\e(X,t)\le-\e\log\sigma$ throughout the inner region for $t\ge\delta$.

\smallskip\noindent\textbf{Case 2. The exterior region $|X|\ge r$.}
For $|X|\ge r$, let
\[
 z^\e(X,t)=\frac{A\bigl(x^2+a(|y|-\e)^2\bigr)}{t}
        +Bt-\e\log\sigma,\quad t>0.
\]
Now, for $\e\le r/2$, we have
$$
x^2+a(|y|-\e)^2\ge d:=\frac{\min\{1,a\}r^2}{4}.
$$
Choose $A \ge 1/(2\min\{1,a\})$ and $B = A(1+a)^2/d$. For $y\ne 0$ and $\e < 1$, direct computation gives
\begin{align*}
&z^\e_t-\e\Delta z^\e+|\nabla z^\e|^2+1-e^{-z^\e/\e}\\
&=\frac{A(4A-1)x^2+Aa(4Aa-1)(|y|-\e)^2}{t^2}
  -\frac{2\e A(1+a)}{t}+B+1-e^{-z^\e/\e}\\
&\ge \frac{Ad}{t^2}-\frac{2\e A(1+a)}{t}+B\ge 0.
\end{align*}
On the road, we have
\begin{align*}
 \db{z^\e_y}+2a\bigl(\e z^\e_{xx}-(z^\e_x)^2\bigr)
 &= -\frac{4aA\e}{t}
    +2a\left(\frac{2A\e}{t}-\left(\frac{2Ax}{t}\right)^2\right)\\
 &= -\frac{8aA^2x^2}{t^2}\le0.
\end{align*}
Thus $w=\exp(-z^\e/\e)$ is a subsolution of \eqref{eq:ue} for $|X|\ge r$ and $t>0$.
Since $x^2+a(|y|-\e)^2\ge d>0$, $w$ extends continuously to $w(X,0)=0\le u^\e(X,\delta)$.
On $|X|=r$, Case~1 gives $w(X,t)\le\sigma\le u^\e(X,t+\delta)$. For each $T>0$, $w(X,t)\to0$ as $|X|\to\infty$ uniformly for $0\le t\le T$. Since $u^\e(X,t+\delta)$ is a nonnegative solution of \eqref{eq:ue}, parabolic comparison gives $w(X,t)\le u^\e(X,t+\delta)$, or equivalently
\[
v^\e(X,t+\delta)\le z^\e(X,t),\quad |X|\ge r,\quad t>0.
\]

On the cylinder $[-1/\delta,1/\delta]^2\times[2\delta,1/\delta]$ in
\eqref{eq:ubv}, combining the two cases gives
\[
\begin{cases}
v^\e(X,t)\le-\e\log\sigma\le-\log\sigma,
   & |X|\le r,\\[0.5em]
v^\e(X,t)\le z^\e(X,t-\delta)
   \le \dfrac{A(1+a)}{\delta^3}+\dfrac{B}{\delta}-\log\sigma,
   & |X|\ge r.
\end{cases}
\]
Thus \eqref{eq:ubv} holds with
$C(\delta)=A(1+a)/\delta^3+B/\delta-\log\sigma$.
Combining \eqref{eq:phase-lower} with \eqref{eq:ubv}, we obtain on this cylinder
\[
-\log M\le -\e\log M\le v^\e(X,t)\le C(\delta)
\]
for all sufficiently small $\e$, since $M\ge1$ and $\e\le1$.
Given a compact set $K\subset\bbR^2\times\bbR_+$, choose $\delta$ small
enough that the cylinder contains $K$. Then
$\sup_K|v^\e|\le\max\{\log M,C(\delta)\}$, proving part~(1).

For part~(4), Lemma~\ref{le:exponential-upper} gives
\begin{align*}
u^\e(X,t)&=u(X/\e,t/\e)
 \le C_L\exp\!\left(\frac{-L|x|-aL^2|y|+Q_Lt}{\e}\right),\\
v^\e(X,t)&=-\e\log u^\e(X,t)
 \ge L|x|+aL^2|y|-Q_Lt-\e\log C_L.
\end{align*}
This proves \eqref{eq:phase-away} for $t\ge0$, with $-\e\log 0=+\infty$.
\end{proof}

\end{appendices}

\section*{Acknowledgments}

This work was supported by the Young Scientists Fund of the National Natural Science Foundation of China (Grant No. 12301265); the Hubei Provincial Natural Science Foundation of China (Grant No. 2023AFB077); the Postdoctoral Fellowship Program of the China Postdoctoral Science Foundation (Grant No. GZB20230684); and the ``CUG Scholar'' Scientific Research Funds at China University of Geosciences (Wuhan) (Grant No. 2022146). 

The author is grateful to Prof. Su Linlin at Southern University of Science and Technology, Prof. Wang Xuefeng at The Chinese University of Hong Kong, and Prof. Lam King-Yeung at The Ohio State University for their valuable suggestions and insightful discussions. The author also thanks the reviewers for their careful reading and constructive comments.

\noindent\textbf{Use of AI.} The author used OpenAI Codex to polish the English, improve the organization of the manuscript, and clarify the presentation of the proofs. The author takes full responsibility for the content of the paper.

\bibliographystyle{siam}
\bibliography{reference}

\end{document}